\documentclass[10pt,reqno]{amsart}
\usepackage{amsmath,amssymb,latexsym,soul,cite,mathrsfs}

\usepackage{comment,xcolor,color,enumitem,graphicx}
\usepackage[colorlinks=true,urlcolor=blue,
citecolor=red,linkcolor=blue,linktocpage,pdfpagelabels,
bookmarksnumbered,bookmarksopen]{hyperref}
\usepackage[english]{babel}
\usepackage{enumitem}
\usepackage{tikz}
\usepackage{xcolor}
\usepackage{color,enumitem,graphicx}
\usepackage[colorlinks=true,urlcolor=blue,
citecolor=red,linkcolor=blue,linktocpage,pdfpagelabels,
bookmarksnumbered,bookmarksopen]{hyperref}
\usepackage[english]{babel}
\usepackage{enumitem}

\usepackage{float}
\usepackage[table,xcdraw]{xcolor}

\usepackage[left=2.2cm,right=2.2cm,top=2.6cm,bottom=2.4cm]{geometry}

\makeatletter
\newcommand{\leqnomode}{\tagsleft@true}
\newcommand{\reqnomode}{\tagsleft@false}
\makeatother

\date{}
\def\nd{\noindent}
\newtheorem{theorem}{Theorem}[section]
\newtheorem{definition}{Definition}[section]
\newtheorem{cor}{Corollary}[section]
\newtheorem{proposition}{Proposition}[section]

\newtheorem{remark}{Remark}[section]
\newtheorem{exm}{Example}[section]

\thanks{Corresponding author: claudiney@ufj.edu.br}

\thanks{The second author was partially supported by FAPESP through the postdoctoral fellowship grant 2025/12051-6. The fourth author was also partially supported by CNpq with grants 351560/2025-4. }

\begin{document} 

\title[A Two-Parameter Critical Problem for the Fractional $p$-Laplacian with Concave-Convex Nonlinearities]
      {A Two-Parameter Critical Problem for the Fractional $p$-Laplacian with Concave-Convex Nonlinearities}

\vspace{1cm}
\author{C. Goulart}
\address{C. Goulart \newline Universidade Federal de Jata\'i, Jata\'i-GO, Brazil}
\email{\tt claudiney@ufj.edu.br}

\author{Eduardo D. Lima}
\address{Eduardo D. Lima \newline Universidade Federal de S\~ao Carlos, S\~ao Carlos - SP, Brazil}
\email{\tt eduardo.lima@ufscar.br}

\author{Jefferson L. A. Oliveira}
\address{Jefferson L. A. Oliveira \newline Universidade Federal do Tocantins, Arraias-TO, Brazil}
\email{\tt jefferson\_luis@uft.edu.br}

\author{Edcarlos D. Silva}
\address{Edcarlos D. Silva \newline Universidade Federal de Goi\'as, IME, Goi\^ania-GO, Brazil}
\email{\tt edcarlos@ufg.br}


\begin{abstract}
In this work, we establish the existence and multiplicity of solutions for a nonlocal critical problem driven by the fractional $p$-Laplacian in the whole space $\mathbb{R}^N$. More precisely, we consider the problem
\[
(-\Delta)_p^s u + V(x) |u|^{p-2} u = \lambda a(x) |u|^{q-2} u + \gamma b(x) |u|^{p_s^*-2} u \quad \text{in } \mathbb{R}^N,\,\, u \in W^{s,p}(\mathbb{R}^N),
\]
where $s \in (0,1)$, $N > ps$, $1 < q < p < p_s^* = Np/(N-sp)$, $\lambda > 0$, $\gamma > 0$, and $V, a, b$ are suitable weight functions. The problem presents three main sources of difficulty: the lack of compactness due to the critical Sobolev exponent $p_s^*$, the combined effect of concave-convex nonlinearities, and the nonlocal and quasilinear nature of the operator $(-\Delta)_p^s$. Hence, by using the Nehari manifold method with generalized Rayleigh quotient, we obtain refined results on the existence of Palais–Smale sequences where the Palais–Smale condition is verified for some specific ranges on $\gamma > 0$. Our analysis extends and unifies several classical results from the literature to the fractional $p$-Laplacian framework with weights, where the assumption $\lambda > 0$ is not required to be small enough.
\end{abstract}

\maketitle

\section{Introduction}

In this work, we establish the existence and multiplicity of solutions for the nonlocal critical problem
\begin{equation}\label{principal}\tag{$P_{\lambda}$}
\left\{
\begin{array}{ll}
\displaystyle (-\Delta)^s_p u + V(x) |u|^{p-2} u = \lambda a(x) |u|^{q-2} u + \gamma b(x) |u|^{p_s^*-2}u & \text{in } \mathbb{R}^N,\\[4pt]
\displaystyle u \in W^{s,p}(\mathbb{R}^N),
\end{array}
\right.
\end{equation}
where $\gamma > 0$, $\lambda \in (0,\lambda^*)$, $N > ps$ with $s \in (0,1)$ fixed, and $1 < q < p < p_s^* = Np/(N-ps)$. Notice that the parameter $\lambda > 0$ is used in the nonlinear Rayleigh quotient. Following \cite{neza}, the fractional $p$-Laplacian is defined by
\[
(-\Delta)^s_p u(x) := 2 \lim_{\varepsilon \to 0^+}
\int_{\mathbb{R}^N \backslash B_\varepsilon(x)}
\frac{|u(x) - u(y)|^{p-2}(u(x) - u(y))}{|x-y|^{N+sp}}\, dy.
\]
The main goal of this paper is to prove existence and multiplicity results for Problem~\eqref{principal} for suitable values of $\lambda$ and $\gamma$. Later on, we shall assume some hypotheses on potentials $a,b$ and $V$.

Fractional diffusion operators have emerged as fundamental tools for modeling anomalous transport phenomena in complex systems. In physics, the fractional Laplacian $(-\Delta)^s$ naturally arises in the description of L\'evy flights and long-range interactions, where the mean square displacement scales superlinearly with time, in contrast to classical Brownian motion \cite{PhysRevLett.110.064502, Metzler2000}. Critical problems for the fractional $p$-Laplacian appear in non-Newtonian fluid dynamics, see \cite{NonNewtonian2018}. Furthermore, such operators are central in models of turbulent flows and in the description of anomalous diffusion in plasma physics \cite{Turbulence2015}.
Similarly, in chemistry and biology, fractional operators are used to model reaction-diffusion processes with memory effects and nonlocal interactions, see \cite{PopBiol2016}. Critical growth nonlinearities arise in such models when the reaction term saturates at a maximal rate, a situation analogous to the Fisher--KPP equation with critical exponent \cite{FisherKPP2019}.

The study of elliptic problems involving critical Sobolev exponents dates back to the landmark work of Brezis and Nirenberg \cite{BZ}. In particular, they considered
\[
\begin{cases}
-\Delta u = \lambda u + u^{2^*-1} & \text{in } \Omega,\\
u = 0 & \text{on } \partial\Omega,
\end{cases}
\]
where $\Omega \subset \mathbb{R}^N$ ($N\ge 3$) is a bounded domain and $2^*=2N/(N-2)$ denotes the critical Sobolev exponent. The main obstacle comes from the lack of compactness of the embedding $H_0^1(\Omega)\hookrightarrow L^{2^*}(\Omega)$. Brezis and Nirenberg overcame this difficulty by proving that the associated energy functional satisfies the Palais–Smale condition below a critical threshold level related to the best Sobolev constant. This result was extended to the quasilinear $p$-Laplacian setting in \cite{GV1989, GMP2000}. In \cite{GP1994}, the authors studied
\[
\begin{cases}
-\Delta_p u = \lambda |u|^{p-2}u + |u|^{p^*-2}u & \text{in } \Omega,\\
u = 0 & \text{on } \partial\Omega,
\end{cases}
\]
with $p^*=Np/(N-p)$. More recently, the fractional counterpart of the Brezis–Nirenberg problem (involving $(-\Delta)^s$) was established in \cite{SV2014}. In \cite{MiyagakiMotreanuPereira2020}, the authors investigated
\[
\begin{cases}
(-\Delta)^s u = -\lambda u^{q-2} + a u + b (u^+)^{2_s^*-1} & \text{in } \Omega,\\
u = 0 & \text{in } \mathbb{R}^N\backslash\Omega,
\end{cases}
\]
with $q\in(1,2)$, $a,b>0$, and they proved the existence of two solutions for sufficiently small $\lambda>0$. Important results for critical problems involving the fractional $p$-Laplacian have also appeared; we refer the reader to \cite{Molica2017} and the references therein.


Considerable attention has recently been devoted to fractional critical problems in unbounded domains. Shen \cite{Shen2024} obtained positive ground state solutions for a fractional Laplacian equation with critical growth in strip-like unbounded domains, using variational methods and Br\'ezis–Kato estimates to derive $L^\infty$ bounds and regularity. This work highlights the delicate interplay between the lack of compactness due to the critical exponent and the non-compactness of the domain, which often requires refined concentration–compactness arguments \cite{BonderSaintierSilva2018}.

For the fractional $p$-Laplacian, progress has been made both in bounded and unbounded settings. In bounded domains, Zhang \cite{Goy} proved existence and multiplicity for a critical concave–convex problem, while Daoues, Hammami, and Saoudi \cite{DHS2021} investigated the combined effects of concave and convex nonlinearities, obtaining multiple positive solutions. In the whole space $\mathbb{R}^N$, Chen and Yang \cite{ChenYang2020} studied a fractional $(p,q)$-Laplacian problem with critical Hardy–Sobolev nonlinearities. More recently, Echarghaoui et al. \cite{Echarghaoui2024} considered a critical fractional $p$-Laplacian system with concave nonlinearities in bounded domains. Here we refer the reader to the important works \cite{Vincenzo, Ambrosio2016}. Notice that the nonlinearities with critical and concave-convex terms have a rich geometry for the associated fibering map, which is controlled by the $p$-Laplacian framework. This is one motivation for the present work.

A challenge arises when we consider concave and convex nonlinearities. The pioneering work by Ambrosetti, Brezis, and Cerami \cite{ABC1994} studied the semilinear elliptic problem:
\[
\begin{cases}
-\Delta u = \lambda u^q + u^p & \text{in } \Omega,\\
u > 0 & \text{in } \Omega,\\
u = 0 & \text{on } \partial\Omega,
\end{cases}
\]
with $0<q<1<p$. They proved the existence of a threshold $\Lambda>0$ such that two positive solutions exist for $0<\lambda<\Lambda$, at least one for $\lambda=\Lambda$, and none for $\lambda>\Lambda$. This phenomenon has been extensively studied, see \cite{I2005, DHS2021} and the references therein.

In the fractional $p$-Laplacian setting, \cite{Goy} studied a concave–convex problem in a bounded domain, obtaining existence and multiplicity for sufficiently small $\lambda$. More recently, \cite{sub} considered a related problem in the whole space $\mathbb{R}^N$ and obtained existence for $\lambda$ small enough. For sign-changing solutions for the fractional $p$-Laplacian using the Nehari method, we refer to \cite{olim}.

Motivated by the works mentioned above, we focus on problems that combine critical growth with concave–convex nonlinearities. For the fractional Laplacian, \cite{BCSS2015} studied
\[
\begin{cases}
(-\Delta)^s u = \lambda u^q + u^{2_s^*-1} & \text{in } \Omega,\\
u > 0 & \text{in } \Omega,\\
u = 0 & \text{in } \mathbb{R}^N\backslash\Omega,
\end{cases}
\]
and proved the existence of at least two solutions for sufficiently small $\lambda$. These results have been extended to the fractional $p$-Laplacian; see \cite{Goy} for bounded domains. Further developments concerning multiplicity and critical growth in nonlocal problems can be found in \cite{Bueno2020, MiyagakiMotreanuPereira2020, DHS2021}.

On the other hand, the study of critical concave–convex problems for the fractional $p$-Laplacian is a recent subject where much more can be proved. As noted in \cite{Goy, DHS2021}, the nonlocal quasilinear nature of the operator introduces additional technical obstacles. Moreover, most existing works deal with bounded domains and homogeneous Dirichlet conditions, without the presence of a potential $V$ or weights $a$, $b$ in the nonlinearities, which is precisely the setting of our Problem~\eqref{principal}.

In this work, due to the concave–convex structure, we employ the Nehari manifold method together with generalized Rayleigh quotients. Although the critical exponent makes the use of these quotients delicate, we establish suitable assumptions to obtain solutions on $\mathcal{N}^+_{\lambda}$ and $\mathcal{N}^-_{\lambda}$. A key novelty is that the energy of solutions belonging to $\mathcal{N}^-_{\lambda}$ can be positive, negative, or zero, depending on $\lambda$. To the best of our knowledge, this characterization is new even in the local case $s=1$, $p=2$ for critical concave–convex problems. In fact, we prove that extremes $\lambda^*$ and $\lambda_*$ are attained in the critical setting by using Palais-Smale sequences and some fine estimates. For the nonlinear Rayleigh quotient method, we refer the reader to \cite{I2005, IS2018, sub}. For further applications considering the Choquard and Kirchhoff type problems, we refer to \cite{cho, FMT2023, FaraciSilva2019}.

Our analysis faces several difficulties: establishing Palais–Smale sequences (overcome by a careful control of $\gamma$), verifying the Palais–Smale condition for all $\lambda\in(0,\lambda^*)$ (which holds on $\mathcal{N}_{\lambda}^+$ but requires additional control on $\mathcal{N}_{\lambda}^-$), and handling the nonlocal, quasilinear operator in the whole space $\mathbb{R}^N$, where sequences may concentrate or escape to infinity.

A distinctive feature of this work is the presence of two independent parameters $\lambda$ and $\gamma$, controlling the concave and critical terms, respectively. This allows us to study how they jointly affect the geometry of the Nehari manifold and compactness properties. For instance, we ask whether increasing $\gamma$ destroys solutions or, conversely, whether new solutions emerge for large $\gamma$. The present work contributes in this direction, given the existence and multiplicity of solutions for $\gamma > 0$ small enough or large enough.

The presence of the potential $V$ and weights $a$, $b$ enables us to cover and extend several cases from the literature. We consider a general fractional $p$-Laplacian framework in $\mathbb{R}^N$ with a nontrivial potential and weighted nonlinearities, allowing critical growth $p_s^*$ and concave–convex nonlinearities $q<p<p_s^*$ under suitable integrability conditions on the weights.

Our main results can be summarized as follows:

\begin{itemize}
    \item \textbf{Nonlinear Rayleigh quotient for critical problems:} We develop a generalized Rayleigh quotient adapted to the fractional $p$-Laplacian with critical exponent $p_s^*$, defining functionals $\Lambda_n$ and $\Lambda_e$ whose infima provide sharp thresholds for $\lambda$ that control the geometry of the Nehari manifold and the existence of Palais–Smale sequences.
    
    \item \textbf{Existence of Palais–Smale sequences on $\mathcal{N}_\lambda^-$ independent of $\gamma$:} For $\lambda \in (0,\lambda_*]$, we prove that a Palais–Smale sequence on $\mathcal{N}_\lambda^-$ exists for every $\gamma>0$ where $\gamma > 0$ is sufficiently small or sufficiently large. This result is new even for local problems and highlights a feature of $\mathcal{N}_\lambda^-$ in the concave–convex critical regime.
    
    \item \textbf{Sign of the energy on $\mathcal{N}_\lambda^-$ according to $\lambda$:} We obtain a complete characterization: $J_\lambda(v)>0$ for $\lambda<\lambda_*$, $J_\lambda(v)=0$ for $\lambda=\lambda_*$, and $J_\lambda(v)<0$ for $\lambda>\lambda_*$ (under additional conditions on $\gamma$). This trichotomy is new even for $s=1$, $p=2$, refining the classical picture where only positive energy solutions appear on the second branch.
    
    \item \textbf{Unified framework for nonlocal critical problems with weights:} We extend classical results (Brezis–Nirenberg, Ambrosetti–Brezis–Cerami, and their fractional counterparts) to the fractional $p$-Laplacian in $\mathbb{R}^N$ with a nontrivial potential $V$ and general weights $a,b$ satisfying suitable integrability conditions. Our analysis proves the compactness properties for the associated energy functional and multiplicity of solutions (at least two distinct solutions) for appropriate ranges of $\lambda$ and $\gamma$. Thereby, we provide a unified approach that extends and generalizes several previous contributions.
\end{itemize}

\medskip

\subsection{Assumptions and main theorems}

Our main goal is to establish sharp conditions for the Problem~\eqref{principal} such that the Nehari method can be applied. Throughout this work, we assume the following:
\begin{description}
    \item[$(A)$] $a \in L^{\infty}_{\mathrm{loc}}(\mathbb{R}^N)$ and $a(x) > 0$ for all $x \in \mathbb{R}^N$;
    \item[$(B_1)$] $b \in L^{\infty}(\mathbb{R}^N)$, $b(x) > 0$ for all $x \in \mathbb{R}^N$, and $\frac{a}{b^{q/p_s^*}} \in L^{\tilde{q}}(\mathbb{R}^N)$, where $\tilde{q} = p_s^*/(p_s^*-q)$;
    \item[$(B_2)$] $\frac{b}{a} \in L^{\infty}(\mathbb{R}^N)$;
    \item[$(V)$] $V \in C(\mathbb{R}^N, \mathbb{R})$ and there exists $V_0 > 0$ such that $\displaystyle V_0 = \inf_{x \in \mathbb{R}^N} V(x)$.
\end{description}

In Example~\ref{ex}, we present functions $a$ and $b$ that satisfy assumptions $(A)$, $(B_1)$, and $(B_2)$. It is important to stress that hypotheses $(V)$ and $(B_1)$ are standard in the study of nonlocal and local elliptic problems. In virtue of these hypotheses, we obtain continuous embeddings from Sobolev spaces into Lebesgue spaces. Let us consider the working space
\[
X = \left\{ u \in W^{s,p}(\mathbb{R}^N) : \int_{\mathbb{R}^N} V(x)|u|^p \,dx < \infty \right\},
\]
where $W^{s,p}(\mathbb{R}^N)$ is the fractional Sobolev space (see \cite{neza}). The space $X$ is endowed with the norm
\[
\|u\| = \left( [u]^p + \int_{\mathbb{R}^N} V(x) |u|^p \,dx \right)^{\frac{1}{p}}, \quad u \in X.
\]
Recall that $[u]$ denotes the well-known Gagliardo seminorm of $u$, given by
\[
[u] = \left( \iint_{\mathbb{R}^{2N}} \frac{|u(x) - u(y)|^p}{|x - y|^{N+sp}} \,dx\,dy \right)^{\frac{1}{p}}.
\]
We emphasize that $X$ is a reflexive and separable Banach space. In virtue of assumption $(V)$, the embedding $X \hookrightarrow W^{s,p}(\mathbb{R}^N)$ is continuous. Furthermore, for each $t \in [p, p_s^*]$, we have the continuous embedding $W^{s,p}(\mathbb{R}^N) \hookrightarrow L^t(\mathbb{R}^N)$ (see \cite[Theorem 6.7]{neza}). Now we introduce the following definitions.

\begin{definition}
For $u, v \in X$, we denote by $\langle u, v\rangle$ the duality pairing between $X$ and its dual $X^*$, defined by
\[
\langle u, v\rangle =
\iint_{\mathbb{R}^{2N}}
\frac{|u(x)-u(y)|^{p-2}(u(x)-u(y))(v(x)-v(y))}
{|x-y|^{N+sp}}\,dx\,dy
+ \int_{\mathbb{R}^N} V(x)|u|^{p-2} u v \,dx .
\]
\end{definition}

\begin{definition}
We say that $u \in X$ is a weak solution of Problem~\eqref{principal} if
\[
\langle u, v\rangle
- \lambda \int_{\mathbb{R}^N} a(x)|u|^{q-2} u v \,dx
- \gamma \int_{\mathbb{R}^N} b(x)|u|^{p_s^*-2} u v \,dx = 0
\]
holds for every $v \in X$.
\end{definition}

In this work we use the following notation:
\[
\|u\|_{q,a}^q := \int_{\mathbb{R}^N} a(x)|u|^q \,dx, \quad
\|u\|_{p_s^*,b}^{p_s^*} := \int_{\mathbb{R}^N} b(x)|u|^{p_s^*} \,dx, \quad u \in X.
\]
Define the energy functional $J_{\lambda}: X \to \mathbb{R}$ by
\[
J_{\lambda}(u) = \frac{1}{p}\|u\|^p - \frac{\lambda}{q} \int_{\mathbb{R}^N} a(x)|u|^q \,dx - \frac{\gamma}{p_s^*} \int_{\mathbb{R}^N} b(x)|u|^{p_s^*} \,dx
= \frac{1}{p}\|u\|^p - \frac{\lambda}{q} \|u\|_{q,a}^q - \frac{\gamma}{p_s^*} \|u\|_{p_s^*,b}^{p_s^*},\,\,\,\,\, \lambda, \gamma > 0.
\]
Under our hypotheses, $J_\lambda$ is well defined and belongs to $C^1(X,\mathbb{R})$. Furthermore, its G\^{a}teaux derivative is given by
\[
J'_{\lambda}(u)v = \langle u, v\rangle - \lambda \int_{\mathbb{R}^N} a(x)|u|^{q-2} u v \,dx - \gamma \int_{\mathbb{R}^N} b(x)|u|^{p_s^*-2} u v \,dx
\]
for all $u, v \in X$. Hence, $u \in X$ is a critical point of $J_\lambda$ if and only if $u$ is a weak solution of Problem~\eqref{principal}.

From now on, we consider the Nehari set (see \cite{nehari1, nehari2}) defined by
\begin{equation}\label{NE}
\mathcal{N}_{\lambda} = \{ u \in X \backslash \{0\} : J'_{\lambda}(u)u = 0 \}
= \left\{ u \in X \backslash \{0\} : \|u\|^p = \lambda \|u\|_{q,a}^q + \gamma \|u\|_{p_s^*,b}^{p_s^*} \right\}.
\end{equation}
As in \cite{Tar}, we split the Nehari manifold into three disjoint subsets:
\begin{align*}
\mathcal{N}_{\lambda}^+ &= \{ u \in \mathcal{N}_{\lambda} : J''_{\lambda}(u)(u,u) > 0 \},\\
\mathcal{N}_{\lambda}^0 &= \{ u \in \mathcal{N}_{\lambda} : J''_{\lambda}(u)(u,u) = 0 \},\\
\mathcal{N}_{\lambda}^- &= \{ u \in \mathcal{N}_{\lambda} : J''_{\lambda}(u)(u,u) < 0 \}.
\end{align*}
It is important to emphasize that $J_\lambda$ does not belong to $C^2(X,\mathbb{R})$. However, the mapping $u \mapsto J''_{\lambda}(u)(u,u)$ is well defined and belongs to $C^1(X,\mathbb{R})$. This property is sufficient for our purposes using the Nehari method. Moreover, for $u \in \mathcal{N}_{\lambda}$, we deduce that
\[
J''_{\lambda}(u)(u,u) = p\|u\|^p - \lambda q \|u\|_{q,a}^q - p_s^* \gamma \|u\|_{p_s^*,b}^{p_s^*}.
\]
It is worth mentioning that $\mathcal{N}_{\lambda}$ is not always a manifold. However, under our hypotheses, $\mathcal{N}_{\lambda}$ is a $C^1$ manifold due to the fact that $\mathcal{N}_{\lambda}^0 = \emptyset$, see Proposition~\ref{combinedresult} ahead.

Next, we consider the set of all nontrivial functions with zero energy for $J_\lambda$:
\[
\mathcal{E} = \{ u \in X \backslash \{0\} : J_{\lambda}(u) = 0 \}.
\]
It is not hard to check that
\begin{equation}\label{elen}
u \in \mathcal{N}_{\lambda} \quad \text{if and only if} \quad
\lambda = \frac{\|u\|^p - \gamma \|u\|_{p_s^*,b}^{p_s^*}}{\|u\|_{q,a}^q}
\end{equation}
and
\begin{equation}\label{elee}
u \in \mathcal{E} \quad \text{if and only if} \quad
\lambda = \frac{\frac{1}{p}\|u\|^p - \frac{\gamma}{p_s^*}\|u\|^{p_s^*}_{p_s^*,b}}{\frac{1}{q}\|u\|^q_{q,a}}.
\end{equation}
Furthermore, we observe that $\|u\|_{q,a} > 0$ for all $u \in X \backslash \{0\}$. Here, was used the fact that $a(x) > 0$ everywhere.

At this stage, consider the auxiliary functionals $R_n, R_e: X \backslash \{0\} \to \mathbb{R}$ given by
\begin{align}\label{Rquocientes}
R_n(u) &= \frac{\|u\|^p - \gamma \|u\|^{p_s^*}_{p_s^*,b}}{\|u\|^{q}_{q,a}}, \\
R_e(u) &= \frac{\frac{1}{p}\|u\|^p - \frac{\gamma}{p_s^*} \|u\|^{p_s^*}_{p_s^*,b}}{\frac{1}{q}\|u\|^{q}_{q,a}}.
\end{align}
It is not hard to see that $R_n(u) = \lambda$ if and only if $u \in \mathcal{N}_{\lambda}$. Moreover, using \eqref{elee}, we obtain $R_e(u) = \lambda$ if and only if $u \in \mathcal{E}$.

Now we employ the Rayleigh quotient (see \cite{cho}). To this end, we define the functionals
$\Lambda_n, \Lambda_e: X \backslash \{0\} \to \mathbb{R}$ by
\begin{align}\label{L1}
\Lambda_n(u) &:= \max_{t > 0} R_n(tu) = \max_{t > 0} \left\{ \frac{\|tu\|^p - \gamma\|tu\|^{p_s^*}_{p_s^*,b}}{\|tu\|^{q}_{q,a}} \right\},\\
\Lambda_e(u) &:= \max_{t > 0} R_e(tu) = \max_{t > 0} \left\{ \frac{\frac{1}{p}\|tu\|^p - \frac{\gamma}{p_s^*}\|tu\|^{p_s^*}_{p_s^*,b}}{\frac{1}{q}\|tu\|_{q,a}^q} \right\}.
\end{align}

From now on, we consider the parameters $\lambda^* > 0$ and $\lambda_* > 0$ given by
\begin{equation*}
\lambda^* = \inf_{u \in X \backslash \{0\}} \Lambda_n(u), \quad
\lambda_* = \inf_{u \in X \backslash \{0\}} \Lambda_e(u).
\end{equation*}
It is worth emphasizing that $\lambda^* > 0$ is the smallest positive value such that $\mathcal{N}_{\lambda}^0 = \emptyset$ for each $\lambda \in (0, \lambda^*)$; see Proposition~\ref{combinedresult} ahead. Under these conditions, we are able to state our first main results.

\begin{theorem}\label{T1}
Assume that $(A)$, $(B_1)$, $(B_2)$, and $(V)$ hold. Suppose also that $\lambda \in (0, \lambda^*)$. Then there exist $\gamma_0 > 0$ sufficiently small and $\gamma_1 > 0$ sufficiently large such that, for every $\gamma \in (0, \gamma_0) \cup (\gamma_1, \infty)$, Problem~\eqref{principal} admits at least one solution $u \in \mathcal{N}^+_{\lambda}$ with $J_{\lambda}(u) < 0$.
\end{theorem}

\begin{remark}
The next result concerns the existence of solutions in $\mathcal{N}_{\lambda}^{-}$. Such existence is established for $\lambda \in (0,\delta_0)$, where $\delta_0 = \min\{\delta, \lambda^*\}$ (see Proposition~\ref{nivelbaixo} ahead). In this setting, two cases must be considered: $\delta_0 < \lambda_{*}$ and $\delta_0 \geq \lambda_{*}$. The following result describes the sign of the energy of the solutions to Problem~\eqref{principal} in each of these situations.
\end{remark}

\begin{theorem}\label{T2}
Assume that $(A)$, $(B_1)$, $(B_2)$, and $(V)$ hold. Then the following statements hold:
\begin{description}
\item[(i)] For each $\lambda \in \left(0, \min\{\delta_0,\lambda_*\}\right)$ and $\gamma > 0$, 
Problem~\eqref{principal} admits at least one solution $v \in \mathcal{N}_\lambda^-$. Moreover, $J_\lambda(v) > 0$.
\item[(ii)] If $\lambda = \lambda_* < \delta_0$ and $\gamma > 0$, then Problem~\eqref{principal} admits at least one solution $v \in \mathcal{N}_\lambda^-$ such that $J_\lambda(v) = 0$.
\item[(iii)] If $\lambda_* < \delta_0$, then there exist $\gamma_0 > 0$ sufficiently small and $\gamma_1 > 0$ sufficiently large such that, for every $\gamma \in (0, \gamma_0) \cup (\gamma_1, \infty)$ and $\lambda \in (\lambda_*,\delta_0)$, Problem~\eqref{principal} admits at least one solution $v \in \mathcal{N}_\lambda^-$ with $J_\lambda(v) < 0$.
\end{description}
\end{theorem}

The following table summarizes the existence results obtained in Theorems~\ref{T1} and~\ref{T2} assuming $\delta_0 > \lambda_*$.

\begin{table}[H]
\centering
\begin{tabular}{|c|c|c|}
\hline
Interval for $\lambda$ and $\gamma$ 
& Type of solution 
& Sign of $J_\lambda$ \\ 
\hline
$\lambda \in (0,\lambda^*)$, $\gamma \in (0,\gamma_0)\cup(\gamma_1, \infty)$
& $u\in\mathcal{N}_\lambda^+$
& $J_\lambda(u)<0$ \\
\hline
$\lambda \in \left(0, \min\{\delta_0,\lambda_*\}\right)$, $\gamma>0$
& $v\in\mathcal{N}_\lambda^-$
& $J_\lambda(v)>0$ \\
\hline
$\lambda=\lambda_* < \delta_0$, $\gamma>0$
& $v\in\mathcal{N}_\lambda^-$
& $J_\lambda(v)=0$ \\
\hline
$\lambda\in(\lambda_*,\delta_0)$, $\gamma\in(0,\gamma_0)\cup(\gamma_1, \infty)$
& $v\in\mathcal{N}_\lambda^-$
& $J_\lambda(v)<0$ \\
\hline
\end{tabular}
\vspace{0.1cm}
\caption{Parameter intervals and types of solutions.}
\end{table}

By combining Theorems~\ref{T1} and~\ref{T2}, we obtain the following multiplicity result.

\begin{cor}\label{coro1}
Assume that $(A)$, $(B_1)$, $(B_2)$, and $(V)$ hold. Then there exist $\gamma_0 > 0$ sufficiently small and $\gamma_1 > 0$ sufficiently large such that, for every $\gamma \in (0, \gamma_0) \cup (\gamma_1, \infty)$ and $\lambda \in (0, \delta_0)$, Problem~\eqref{principal} admits at least two distinct solutions $u$ and $v$ with $u \in \mathcal{N}_\lambda^+$ and $v \in \mathcal{N}_\lambda^-$.
\end{cor}

\begin{remark}
In Figure~\ref{f1}, we present the behavior of the fibers associated with the energy functional $J_{\lambda}$, according to the magnitude of the parameter $\lambda$.
\begin{figure}[h!]
    \centering
    \includegraphics[width=0.58\linewidth]{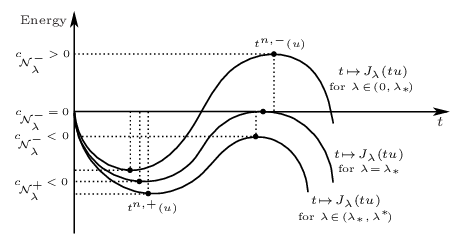}
    \caption{Behavior of the fibers of the energy functional $J_{\lambda}$.}
    \label{f1}
\end{figure}
\end{remark}

\begin{remark}
Our main results are new even for the case $a \equiv 1$ and $b \equiv 1$, provided that some suitable assumptions are imposed on the potential $V$. More precisely, assuming $a \equiv b \equiv 1$, we also require $\frac{1}{V^{p-1}} \in L^1(\mathbb{R}^N)$. The latter condition implies that $X$ is compactly embedded into $L^{t}(\mathbb{R}^N)$ for each $t \in [1, p_s^*)$. Furthermore, our main results are also new for bounded domains $\Omega \subset \mathbb{R}^N$. For this case, we can prove our main results taking into account the compact embedding of the fractional Sobolev spaces $W^{s,p}(\Omega)$ into the Lebesgue spaces $L^{t}(\Omega)$ for $t \in [1, p_s^*)$.
\end{remark}

\begin{remark}
Using the same ideas as in the proof of Proposition~\ref{n+ps} ahead, we obtain an existence result in the case $\gamma = 1$. In this case, the existence of a Palais–Smale sequence can be established provided that $\lambda$ is sufficiently small. In particular, this condition allows us to prove the existence of two distinct solutions $u \in \mathcal{N}^+_{\lambda}$ and $v \in \mathcal{N}^-_{\lambda}$ whenever $\lambda < \delta_0$, where $\delta_0$ is given in Proposition~\ref{nivelbaixo} ahead. This result is consistent with classical results in the literature (see, e.g., \cite{BCSS2015, ABC1994, Goy}). Hence, our results extend the aforementioned ones.
\end{remark}

The results obtained in this paper can be extended in several directions. A natural generalization consists in replacing the fractional $p$-Laplacian $(-\Delta)_p^s$ by more general nonlocal operators of $(p,q)$-type. For instance, one could consider the fractional $(p,q)$-Laplacian
\[
(-\Delta)_p^s u + (-\Delta)_q^s u,
\]
which has been studied in the context of double-phase problems and appears in models of heterogeneous materials \cite{DePieroMingione2023}. From a mathematical point of view, we refer the reader to \cite{co1,ambro}.  Moreover, one could investigate the case of critical Hardy–Sobolev nonlinearities using the tools established in the present work. In fact, the nonlinear Rayleigh quotient approach and the analysis of Palais–Smale sequences on the Nehari manifold are flexible enough to be adapted for more general settings. Once again, we need to provide suitable compactness and embedding properties for this more general framework.

\subsection{Notation}
In this work, we use the following notation:
\begin{itemize}
    \item $\|u\|^{s}_{s,\tau} = \displaystyle\int_{\mathbb{R}^N} \tau(x)|u|^s \,dx$.
    \item $\langle\cdot,\cdot\rangle$ denotes the duality pairing between $X$ and its dual $X^*$.
    \item $C, C_1, C_2, \mathcal{C}_1, \mathcal{C}_2, \dots$ denote positive constants.
    \item $\|\cdot\|_p$ denotes the norm of $L^p(\mathbb{R}^N)$, $p \in (1, \infty]$.
    \item $B(x, R)$ denotes the ball with center $x$ and radius $R$.
\end{itemize}

\begin{remark}\label{remark1}
Suppose that $(A)$ and $(B_1)$ hold. Then
\[
\|u\|_{q,a} \leq C \|u\|_{p_s^*,b}.
\]
Indeed, using H\"older's inequality with exponents $\frac{p_s^*}{q}$ and $\tilde{q} = \frac{p_s^*}{p_s^*-q}$, we obtain
\[
\|u\|_{q,a}^{q} = \int_{\mathbb{R}^N} a(x) |u|^q \,dx
= \int_{\mathbb{R}^N} \left[ \frac{a(x)}{(b(x))^{q/p_s^*}} \right] (b(x))^{q/p_s^*} |u|^{q} \,dx
\leq \left( \int_{\mathbb{R}^N} \left[ \frac{a(x)}{(b(x))^{q/p_s^*}} \right]^{\tilde{q}} dx \right)^{\frac{1}{\tilde{q}}}
\left( \int_{\mathbb{R}^N} b(x) |u|^{p_s^*} \,dx \right)^{\frac{q}{p_s^*}}.
\]
Thus, $
\|u\|_{q,a}^{q} \leq C_0 \, \|u\|_{p_s^*,b}^{q},
$
where $C_0 > 0$ is finite. The desired result follows from the last assertion.
\end{remark}

\subsection{Outline}
The remainder of the paper is organized as follows. Section \ref{preliminares} contains preliminary results on the nonlinear Rayleigh quotient and the Nehari manifold. In Section \ref{secao3} we prove the existence of Palais–Smale sequences on the sets $\mathcal{N}_{\lambda}^{+}$ and $\mathcal{N}_{\lambda}^{-}$. Section \ref{secao4} is devoted to the existence of solutions in $\mathcal{N}^-_{\lambda}$ and $\mathcal{N}^+_{\lambda}$. Finally, the Appendix \ref{apendiceA} (Section~5) collects some auxiliary results.

\section{Preliminaries}\label{preliminares}

In this section, we present some basic and important results that will be used throughout the paper. To begin our discussion, we consider the best Sobolev embedding constant given by
\begin{equation}\label{sb}
S_b = \inf_{u \in X \backslash \{0\}} \frac{\|u\|^p}{\|u\|_{p_s^*,b}^p}.
\end{equation}
By definition, for every $u \in X \backslash \{0\}$ we have $\|u\|_{p_s^*,b} \leq S_b^{-1/p} \|u\|$. Under suitable assumptions, one can prove that there is no function $u \in X$ attaining $S_b$, see Proposition~\ref{sbb}. The next result is used to show that the energy functional $J_{\lambda}$ is well defined and belongs to $C^1(X,\mathbb{R})$.

\begin{proposition}\label{aq}
Suppose that assumptions $(A)$ and $(B_1)$ hold. Let $(u_k) \subset X$ be a sequence such that $u_k \rightharpoonup u$ in $X$. Then
\[
\int_{\mathbb{R}^N} a(x) |u_k - u|^q \, dx = o_k(1) \quad \text{as } k \to \infty.
\]
Moreover, $\displaystyle \lim_{k\to \infty} \|u_k\|_{q,a} = \|u\|_{q,a}$.
\end{proposition}

\begin{proof}
To this end, fix $x_0 \in \mathbb{R}^N$ and $R > 0$. We split the integral as follows:
\[
\int_{\mathbb{R}^N} a(x) |u_k - u|^q \, dx = \int_{\mathbb{R}^N \backslash B(x_0, R)} \frac{a(x)}{(b(x))^{q/p_s^*}} (b(x))^{q/p_s^*} |u_k - u|^q \, dx + \int_{B(x_0, R)} \frac{a(x)}{(b(x))^{q/p_s^*}} (b(x))^{q/p_s^*} |u_k - u|^q \, dx.
\]
Given any $\varepsilon > 0$, hypothesis $(B_1)$ allows us to choose $R > 0$ sufficiently large so that
\[
\int_{\mathbb{R}^N \backslash B(x_0, R)} \left| \frac{a(x)}{(b(x))^{q/p_s^*}} \right|^{\tilde{q}} dx < \varepsilon^{\tilde{q}}.
\]
Now, applying H\"older's inequality with conjugate exponents $\frac{p_s^*}{q}$ and $\tilde{q} = \frac{p_s^*}{p_s^*-q}$, we obtain
\[
\int_{\mathbb{R}^N \backslash B(x_0, R)} a(x) |u_k - u|^q \, dx
\leq \left( \int_{\mathbb{R}^N} b(x) |u_k - u|^{p_s^*} \, dx \right)^{\frac{q}{p_s^*}}
\left( \int_{\mathbb{R}^N \backslash B(x_0, R)} \left| \frac{a(x)}{(b(x))^{q/p_s^*}} \right|^{\tilde{q}} dx \right)^{\frac{1}{\tilde{q}}}
\leq \varepsilon S_b^{-q/p} \|u_k - u\|.
\]
Since $(u_k)$ is bounded in $X$, there exists $C_1 > 0$ such that
\begin{equation}\label{desig1}
\int_{\mathbb{R}^N \backslash B(x_0, R)} a(x) |u_k - u|^q \, dx \leq C_1 \varepsilon.
\end{equation}
On the other hand, using condition $(A)$, we have
\[
\int_{B(x_0, R)} a(x) |u_k - u|^q \, dx \leq \|a\|_{L^{\infty}(B(x_0,R))} \int_{B(x_0, R)} |u_k - u|^q \, dx.
\]
In view of $u_k \rightharpoonup u$ in $X$ and $q \in (1,p)$, the compact embedding $X \hookrightarrow L^q_{\mathrm{loc}}(\mathbb{R}^N)$ implies that $\int_{B(x_0, R)} |u_k - u|^q \, dx \to 0$ as $k \to \infty$. Consequently, for all sufficiently large $k$,
\[
\int_{B(x_0, R)} a(x) |u_k - u|^q \, dx < \varepsilon.
\]
Combining \eqref{desig1} with the preceding local estimate yields
\[
\int_{\mathbb{R}^N} a(x) |u_k - u|^q \, dx
= \int_{\mathbb{R}^N \backslash B(x_0, R)} a(x) |u_k - u|^q \, dx
+ \int_{B(x_0, R)} a(x) |u_k - u|^q \, dx
< (C_1 + 1)\varepsilon
\]
for all sufficiently large $k$. Since $\varepsilon > 0$ is arbitrary, we conclude
\[
\lim_{k \to \infty} \int_{\mathbb{R}^N} a(x) |u_k - u|^q \, dx = 0.
\]
Finally, applying the Br\'ezis--Lieb lemma in the weighted setting, we have
\[
\|u_k\|_{q,a}^q = \|u_k - u\|_{q,a}^q + \|u\|_{q,a}^q + o_k(1).
\]
From the previous step, $\|u_k - u\|_{q,a} \to 0$. Hence,
\[
\lim_{k \to \infty} \|u_k\|_{q,a} = \|u\|_{q,a},
\]
which completes the proof.
\end{proof}

Now, we turn to the proof of the main properties of the functionals $\Lambda_n$ and $\Lambda_e$ introduced in the previous section.

\subsection{Main properties related to the functionals $R_n$ and $R_e$}

Some results in this section are analogous to those established in \cite{sub}, for this reason, most of the proofs will be omitted, as they follow the same lines as in the critical case. The interested reader may also find similar results in \cite{cho}.

\begin{remark}\label{o1}
Let $u \in X \backslash \{0\}$ be a fixed function. Then the following statements hold:
\begin{enumerate}
    \item $R_n(u) = \lambda$ if and only if $J'_{\lambda}(u)u = 0$; $R_n(u) > \lambda$ if and only if $J'_{\lambda}(u)u > 0$; and $R_n(u) < \lambda$ if and only if $J'_{\lambda}(u)u < 0$.
    \item $R_e(u) = \lambda$ if and only if $J_{\lambda}(u) = 0$; $R_e(u) > \lambda$ if and only if $J_{\lambda}(u) > 0$; and $R_e(u) < \lambda$ if and only if $J_{\lambda}(u) < 0$.
\end{enumerate}
\end{remark}

\begin{proposition}\label{P1}
Suppose $(A)$, $(B_1)$, and $(V)$. Let $u \in X \backslash \{0\}$ be a fixed function. Assume also that $R_e(tu) = \lambda$, $\lambda > 0$. Then
\[
\frac{d}{dt} R_e(tu) = q\,\frac{J'_{\lambda}(tu)u}{\|tu\|^q_{q,a}}.
\]
As a consequence, we infer that $\dfrac{d}{dt}R_e(tu) < 0$ if and only if $J'_{\lambda}(tu)tu < 0$,
$\dfrac{d}{dt}R_e(tu) = 0$ if and only if $J'_{\lambda}(tu)tu = 0$, and
$\dfrac{d}{dt}R_e(tu) > 0$ if and only if $J'_{\lambda}(tu)tu > 0$.
\end{proposition}
\begin{proof}
A proof of this result can be found in \cite{cho}.
\end{proof}

\begin{proposition}\label{P3}
Suppose $(A)$, $(B_1)$, and $(V)$. Let $u \in X \backslash \{0\}$ be a fixed function. Assume that $R_n(tu) = \lambda$, $\lambda > 0$. Then we obtain the following identity:
\begin{equation}\label{k}
\frac{d}{dt}R_n(tu) = \frac{1}{t}\,\frac{J''_{\lambda}(tu)(tu, tu)}{\|tu\|^q_{q,a}}.
\end{equation}
Hence, we observe that $\dfrac{d}{dt}R_n(tu) < 0$ if and only if $J''_{\lambda}(tu)(tu, tu) < 0$,
$\dfrac{d}{dt}R_n(tu) = 0$ if and only if $J''_{\lambda}(tu)(tu, tu) = 0$, and
$\dfrac{d}{dt}R_n(tu) > 0$ if and only if $J''_{\lambda}(tu)(tu, tu) > 0$.
\end{proposition}
\begin{proof}
A detailed proof of this result can be found in \cite{sub}.
\end{proof}

\begin{figure}[H]
\centering
\begin{minipage}[b]{0.5\linewidth}
\includegraphics[width=\linewidth]{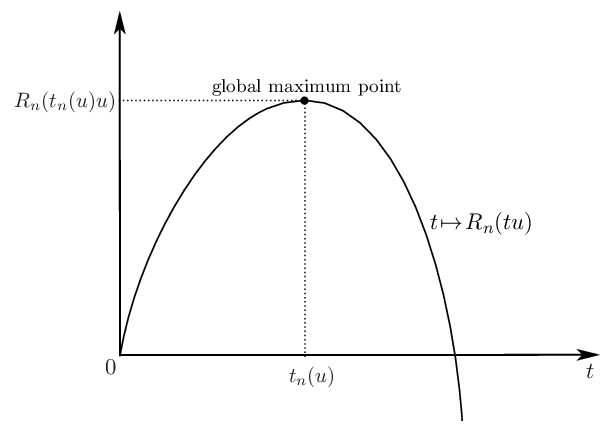}
\end{minipage}
\caption{The fiber $R_n(tu)$.}
\label{f2}
\end{figure}

In what follows, we analyze the fibering maps associated with $R_n$ and $R_e$. To this end, define $Q_n : (0,\infty) \to \mathbb{R}$ by
\begin{equation}\label{Rn}
Q_n(t) := R_n(tu) = \dfrac{t^{p - q} \|u\|^p - \gamma t^{p^*_s - q} \|u\|^{p^*_s}_{p^*_s, b}}{\|u\|^q_{q,a}}, \quad u \in X,\; t > 0.
\end{equation}
It is easy to verify that
\[
\lim_{t \to 0^+} \dfrac{Q'_n(t)}{t^{p - q}} = \dfrac{(p - q)\|u\|^p}{\|u\|^q_{q,a}} > 0.
\]
Hence, $Q'_n(t) > 0$ for small $t>0$. Similarly,
\[
\lim_{t \to \infty} \dfrac{Q'_n(t)}{t^{p^*_s - q}} = \dfrac{- \gamma \|u\|^{p^*_s}_{p^*_s, b}}{\|u\|^q_{q,a}} < 0.
\]
Then, $Q_n'(t) < 0$ for large $t>0$. Moreover,
\begin{equation}\label{rnn}
Q'_n(t) = 0 \Leftrightarrow t = t_n(u) := \left[\frac{(p - q)}{(p^*_s - q)\gamma} \frac{\|u\|^p}{\|u\|^{p^*_s}_{p^*_s,b}}\right]^{\frac{1}{p^*_s - p}}.
\end{equation}
Thus $t_n(u) > 0$ is the unique critical point of $Q_n$ which is a global maximum, see Figure~\ref{f2}.

For the functional $R_e$ we proceed analogously. Define $Q_e(t) := R_e(tu)$, $t>0$. Then there exists a unique critical point $t_e(u) > 0$ given by
\begin{equation}\label{tee}
t_e(u) := \left[\frac{(p - q)p^*_s}{(p^*_s - q)\gamma p} \dfrac{\|u\|^p}{\|u\|_{p^*_s,b}^{p^*_s}}\right]^{\frac{1}{p^*_s - p}}, \quad u \in X \backslash \{0\}.
\end{equation}
Moreover, $t_e(u)$ is a maximum of $t \mapsto Q_e(t)$. In view of \eqref{rnn} and \eqref{tee} we also have
\begin{equation}\label{22}
t_e(u) = \left[\frac{p^*_s}{p}\right]^{\frac{1}{p^*_s - p}} t_n(u) > t_n(u), \quad u \in X \backslash \{0\}.
\end{equation}

\begin{remark}\label{O30}
Recall also that $Q'_e(t) > 0$ for $t \in (0, t_e(u))$, $Q'_e(t) = 0$ at $t = t_e(u)$ and $Q'_e(t) < 0$ for $t > t_e(u)$.
\end{remark}

Now we are able to prove the following relation between $Q_n$ and $Q_e$.

\begin{proposition}\label{go}
Suppose $(A)$, $(B_1)$, and $(V)$. Then for $u \in X \backslash \{0\}$ and $t > 0$,
\[
Q_n(t) - Q_e(t) = \frac{t}{q} Q_e'(t).
\]
\end{proposition}
\begin{proof}
A direct computation gives
\[
Q_n(t) - Q_e(t) = \frac{\frac{p - q}{p} t^{p - q}\|u\|^p - \frac{(p^*_s - q)}{p^*_s} t^{p^*_s - q} \gamma \|u\|^{p^*_s}_{p^*_s,b}}{\|u\|^q_{q,a}} = \frac{t}{q} Q_e'(t),
\]
which concludes the proof.
\end{proof}

\begin{remark}\label{kkk}
From Proposition~\ref{go} and Remark~\ref{O30} it follows that
\[
Q_n(t) > Q_e(t) \Leftrightarrow t \in (0, t_e(u)), \quad
Q_n(t) < Q_e(t) \Leftrightarrow t \in (t_e(u), \infty), \quad
Q_n(t) = Q_e(t) \Leftrightarrow t = t_e(u).
\]
\end{remark}

\begin{remark}\label{imp1}
Since $\Lambda_n(u) = R_n(t_n(u)u)$, we obtain
\[
\Lambda_n(u) = \dfrac{c_{p,q,p_s^*}}{\gamma^{\frac{p-q}{p_s^*-p}}}\dfrac{\|u\|^{\frac{p(p_s^*-q)}{p_s^*-p}}}{ \|u\|_{q,a}^q \|u\|_{p_s^*,b}^{\frac{p_s^*(p - q)}{p_s^* - p}}},
\]
where $c_{p,q,p_s^*} = \left(\frac{p - q}{p_s^* - q}\right)^{\frac{p - q}{p_s^* - p}}\left(\frac{p_s^* - p}{p_s^* - q}\right) > 0$. Similarly,
\[
\Lambda_e(u) := R_e(t_e(u)u) = \frac{k_{p,q,p^*_s}}{\gamma^{\frac{p - q}{p^*_s - p}}} \frac{\|u\|^{\frac{p(p^*_s-q)}{p^*_s-p}}}{ \|u\|^q_{q,a} \|u\|^{\frac{p^*_s(p - q)}{p^*_s - p}}_{p^*_s,b}},
\]
with $$k_{p,q,p^*_s} = \displaystyle \frac{q}{p} \left(\frac{p^*_s}{p}\left(\frac{p - q}{p^*_s - q}\right)\right)^{\frac{p - q}{p^*_s - p}} \frac{p^*_s - p}{p^*_s - q}.$$
\end{remark}

The analysis now diverges from the subcritical cases studied in the literature on Rayleigh quotients (see, e.g., \cite{sub, IS2018}). In the subcritical setting, compactness of the embeddings allows a direct minimization argument to show that $\lambda^*$ and $\lambda_*$ are attained. In our critical framework, however, the lack of compactness due to the exponent $p_s^*$, together with the fact that the problem is described in $\mathbb{R}^N$ and involves concave–convex nonlinearities,  does not allow us to apply a direct approach. To overcome these difficulties, we first establish the existence of Palais–Smale sequences for $\Lambda_n$ and $\Lambda_e$ at the levels $\lambda^*$ and $\lambda_*$, respectively. These sequences will be used to recover compactness and to prove that the infima are attained by nontrivial functions in $X$. The next definition and the subsequent propositions are devoted to this crucial step.


\begin{definition}[Palais–Smale sequence]
Let $\Lambda_n: X \to \mathbb{R}$ be a functional defined on a Banach space $X$. A sequence $(u_k) \subset X$ is said to be a \textit{Palais–Smale sequence} at level $c$, denoted by $(PS)_c$ whenever the following conditions hold:
\begin{equation*}
  \Lambda_n(u_k) = c + o_k(1), \,\, \Lambda'_n(u_k) = o_k(1) \,\, \mbox{in} \,\, X^* \,\, \mbox{as} \,\, k \to \infty. 
\end{equation*}
\end{definition}

The next two results are crucial to establish that the extreme values $\lambda^*$ and $\lambda_*$ are actually attained by some nontrivial function in $X$. More precisely, we show the existence of $(PS)_{\lambda^*}$ and $(PS)_{\lambda_*}$ sequences for the functionals $\Lambda_n$ and $\Lambda_e$, respectively.

\begin{proposition}\label{pslambda*}
Suppose that $(A)$, $(B_1)$, and $(V)$ hold. Then there exists a $(PS)_{\lambda^*}$ sequence for $\Lambda_n$.
\end{proposition}

\begin{proof}
By Ekeland's variational principle (see \cite{Dra}, Theorem 7.4.19), there exists a sequence $(u_k) \subset X$ such that
\[
\Lambda_n(u_k) = \lambda^* + o_k(1) \quad \text{and} \quad
\Lambda_n(u_k) \leq \Lambda_n(w) + \frac{1}{k} \|w - u_k\| \quad w \in X.
\]
Take $w = u_k + t\varphi$ with $\varphi \in X$ and $\|\varphi\| = 1$. It follows that
\[
\Lambda_n(u_k + t\varphi) \geq \Lambda_n(u_k) - \frac{1}{k} \|t\varphi\| = \Lambda_n(u_k) - \frac{t}{k}.
\]
Hence,
\[
\frac{\Lambda_n(u_k + t\varphi) - \Lambda_n(u_k)}{t} \geq -\frac{1}{k}.
\]
Letting $t \to 0^+$, we obtain $\Lambda_n'(u_k)\varphi \geq -\dfrac{1}{k}$. Applying the same argument with $-\varphi$ in place of $\varphi$ yields $\Lambda_n'(u_k)\varphi \leq \dfrac{1}{k}$. Therefore,
\[
|\Lambda_n'(u_k)\varphi| \leq \dfrac{1}{k} \quad  \varphi \in X,\ \|\varphi\| = 1.
\]
This implies that $\|\Lambda_n'(u_k)\|_{X^*} = o_k(1)$. Consequently, $\Lambda_n'(u_k) = o_k(1)$ in $X^*$, which completes the proof.
\end{proof}

\begin{proposition}
Suppose that $(A)$, $(B_1)$, and $(V)$ hold. Then there exists a $(PS)_{\lambda_*}$ sequence for $\Lambda_e$.
\end{proposition}

\begin{proof}
Notice that the proof follows exactly the same steps as in the proof of Proposition~\ref{pslambda*}. Therefore, we omit the details.
\end{proof}

In the next result, we prove that the infimum of the functional $\Lambda_n$ is attained by some function $u \in X$. It is important to observe that this result plays a key role throughout the paper.

\begin{proposition}\label{ln}
Assume that $(A)$, $(B_1)$, and $(V)$ hold. Then the following statements hold:
\begin{description}
\item[(i)] $\Lambda_n$ is $0$-homogeneous, that is, $\Lambda_n(tu) = \Lambda_n(u)$ for all $t > 0$ and $u \in X \backslash \{0\}$;
\item[(ii)] $\Lambda_n$ is continuous and bounded from below by a constant $C > 0$;
\item[(iii)] There exists $u \in X \backslash \{0\}$ such that $\displaystyle \lambda^* = \Lambda_n(u) = \inf_{v \in X \backslash \{0\}} \Lambda_n(v)$;
\item[(iv)] Let $u$ be the function obtained in item~(iii). Then $v := t_n(u)u$ is a weak solution of the problem
\begin{equation}\label{aux1}\tag{$\tilde{P}$}
\left\{
\begin{array}{ll}
p(-\Delta)^s_p u + pV(x)|u|^{p-2}u = q\lambda^* a(x)|u|^{q-2}u + p_s^*\gamma b(x)|u|^{p_s^*-2}u & \text{in } \mathbb{R}^N,\\[4pt]
u \in X.
\end{array}
\right.
\end{equation}
\end{description}
\end{proposition}

\begin{proof}
The proof of item~(i) is straightforward. Now, we turn to item~(ii). Recall that the continuity of the quotient $\Lambda_n$ follows from the continuity of the embedding $X \hookrightarrow L^t(\mathbb{R}^N)$, $t \in [p, p_s^*]$, together with hypothesis $(B_1)$. The proof that $\Lambda_n$ is bounded from below can be seen as follows. By an argument analogous to the one in Remark~\ref{remark1}, we obtain
\begin{equation}\label{fh}
\|u\|_{q,a} \leq C \|u\|_{p_s^*,b} \leq C_1\|u\|.
\end{equation}
Moreover, using \eqref{sb}, we have
\begin{equation}\label{gh}
\|u\|_{p_s^*,b}^{p_s^*} \leq S_b^{-p_s^*/p} \|u\|^{p_s^*} := C_2\|u\|^{p_s^*}.
\end{equation}
Consequently, from \eqref{fh} and \eqref{gh} we deduce that
\[
\Lambda_n(u) \geq \frac{c_{p,q,p_s^*}}{\gamma^{\frac{p-q}{p_s^*-p}}}\frac{\|u\|^{\frac{p(p_s^*-q)}{p_s^*-p}}}{C_1 C_2 \|u\|^{q + \frac{p_s^*(p-q)}{p_s^*-p}}} = C > 0,
\]
where $C = C(N,s,p,q,\gamma)$. This completes the proof of (ii).

Now we prove (iii). Notice that $\lambda^* > 0$ due to the fact that $\Lambda_n$ is bounded from below by a positive constant. Let $(u_k) \subset X$ be a $(PS)_{\lambda^*}$ sequence given by Proposition~\ref{pslambda*}. Thus we obtain a sequence $(u_k) \subset X$ satisfying
\begin{enumerate}
    \item $\lambda^* \leq \Lambda_n(u_k) < \lambda^* + \dfrac{1}{k}$ for all $k > 1$;
    \item $\Lambda'_n(u_k) = o_k(1)$.
\end{enumerate}
By definition we know that $\Lambda_n(u_k) = R_n(t_n(u_k)u_k)$. Recall that $w \mapsto \Lambda_n(w)$ is $0$-homogeneous. Hence $\frac{d}{dt}\Lambda_n(t u_k)\big|_{t=1} = 0$. It follows that
\begin{equation}\label{2}
(p-q)\|u_k\|^p - (p_s^*-q)\gamma\|u_k\|_{p_s^*,b}^{p_s^*} = 0.
\end{equation}
Using \eqref{sb} again, we conclude that
\[
\|u_k\| \geq \left[\frac{p-q}{\gamma(p_s^*-q) S_b^{-p_s^*/p}}\right]^{\frac{1}{p_s^*-p}} := C_1 > 0.
\]
Since $\Lambda_n(u_k) \leq \lambda^* + o_k(1)$ and \eqref{2} holds we obtain
\[
0 < C_1 \leq \|u_k\| \leq \left[C_2\frac{p_s^*-q}{p_s^*-p}\right]^{\frac{1}{p-q}} := C_3.
\]
Therefore, there exists $u \in X$ such that $u_k \rightharpoonup u$ in $X$. Suppose, for contradiction, that $u = 0$. For this case, by using $(B_1)$, it is not difficult to show that $\|u_k\|_{q,a} \to 0$ (see Proposition~\ref{aq}). Hence,
\[
\lambda^* \|u_k\|_{q,a}^q \leq \|u_k\|^p - \gamma\|u_k\|_{p_s^*,b}^{p_s^*} \leq \left(\lambda^* + \frac{1}{k}\right)\|u_k\|^q_{q,a}.
\]
From \eqref{2} we conclude that
\[
\lambda^* \|u_k\|_{q,a}^q \leq \left(1 - \frac{p-q}{p_s^*-q}\right)\|u_k\|^p \leq \left(\lambda^* + \frac{1}{k}\right)\|u_k\|^q_{q,a}.
\]
It follows that $\|u_k\|^p \to 0$, which contradicts the fact that $\|u_k\| \geq C_1 > 0$. Thus $u_k \rightharpoonup u $ in $X$ where $u \neq 0.$ As a consequence, we obtain that $u_k \rightharpoonup u$ in $L^{p_s^*}(\mathbb{R}^N)$. Under hypothesis $(B_1)$ we mention also that 
\begin{align*}
\int_{\mathbb{R}^N} a(x)|u_k|^{q-2}u_k\phi &= \int_{\mathbb{R}^N} a(x)|u|^{q-2}u\phi\,dx + o_k(1), \\
\int_{\mathbb{R}^N} b(x)|u_k|^{p_s^*-2}u_k\phi\,dx &= \int_{\mathbb{R}^N} b(x)|u|^{p_s^*-2}u\phi\,dx + o_k(1), \\
\langle u_k,\phi\rangle &= \langle u,\phi\rangle + o_k(1), \quad  \phi \in X.
\end{align*}
Using these estimates together with the fact that $(u_k)$ is a $(PS)_{\lambda^*}$ sequence for $\Lambda_n$, we deduce that
\[
\Lambda'_n(u)u \leq \liminf_{k\to\infty} \Lambda'_n(u_k) u = 0.
\]
Consequently, we obtain $t_n(u) \leq 1$. The latter conditions ensure that
\begin{align*}
\lambda^* \leq \Lambda_n(u) &= R_n(t_n(u)u) - \left(\frac{1}{p_s^*-q}\right) R_n'(t_n(u)u)(t_n(u)u) \\[1ex]
&= \left(\frac{p_s^*-p}{p_s^*-q}\right) \frac{t_n^{p-q}(u) \|u\|^p}{\|u\|_{q,a}^{q}} 
\leq \left(\frac{p_s^*-p}{p_s^*-q}\right) \frac{\|u\|^p}{\|u\|_{q,a}^{q}} \\[1ex]
&\leq \left(\frac{p_s^*-p}{p_s^*-q}\right) \liminf_{k\to\infty} \frac{\|u_k\|^p}{\|u_k\|_{q,a}^{q}} 
= \liminf_{k\to\infty} \left[ R_n(u_k) - \left(\frac{1}{p_s^*-q}\right) R_n'(u_k)u_k \right] \\[1ex]
&= \liminf_{k\to\infty} R_n(u_k) = \liminf_{k\to\infty} \Lambda_n(u_k) = \lambda^*.
\end{align*}
Therefore, $\lambda^*$ is attained by some function $u \in X \backslash \{0\}$. This finishes the proof of (iii).

It remains to prove (iv). To this end, we consider 
\[
\hat{E}_{\lambda}(u) = \hat{F}(u) - \lambda \hat{G}(u),
\]
with
\[
\hat{F}(u) = \|u\|^p - \gamma\|u\|_{p_s^*,b}^{p_s^*}, \quad \hat{G}(u) = \|u\|_{q,a}^q.
\]
Notice that $R_n(u) = \hat{F}(u)/\hat{G}(u)$. We know that
\[
\frac{\hat{F}(t_n(u)u)}{\hat{G}(t_n(u)u)} = R_n(t_n(u)u) = \lambda^*.
\]
Moreover,
\[
\left( \frac{\hat{F}(u)}{\hat{G}(u)} \right)' \varphi = \frac{\hat{F}'(u)\varphi \, \hat{G}(u) - \hat{F}(u) \hat{G}'(u)\varphi}{\hat{G}^2(u)}.
\]
In particular, for $v = t_n(u)u$, we obtain
\[
0 = \frac{1}{\hat{G}(v)} \left[ \hat{F}'(v)\varphi - \frac{\hat{F}(v)}{\hat{G}(v)} \hat{G}'(v)\varphi \right]
= \frac{1}{\hat{G}(v)} \left[ \hat{F}'(v)\varphi - \lambda^* \hat{G}'(v)\varphi \right]
= \frac{1}{\hat{G}(v)} (\hat{E}_{\lambda^*})'(v)\varphi.
\]
Hence, $v$ is a weak solution of Problem \eqref{aux1}. This completes the proof.
\end{proof}

\begin{proposition}\label{le}
Assume that $(A)$, $(B_1)$, and $(V)$ hold. Then we obtain the following statements:
\begin{description}
\item[(i)] $\Lambda_e$ is $0$-homogeneous;
\item[(ii)] $\Lambda_e$ is continuous. Moreover, there exists a constant $C > 0$ such that $\Lambda_e(w) \geq C$ for all $w \in X \backslash \{0\}$;
\item[(iii)] There exists $u \in X \backslash \{0\}$ such that $\displaystyle \lambda_* = \Lambda_e(u) = \inf_{v \in X \backslash \{0\}} \Lambda_e(v)$;
\item[(iv)] Let $u$ be the function obtained in item~(iii). Then $v := t_e(u)u$ is a weak solution of
\begin{equation*}
\left\{
\begin{array}{ll}
(-\Delta)^s_p u + V(x)|u|^{p-2}u = \lambda_* a(x)|u|^{q-2}u + \gamma b(x)|u|^{p_s^*-2}u & \text{in } \mathbb{R}^N,\\[4pt]
u \in X.
\end{array}
\right.
\end{equation*}
\end{description}
\end{proposition}

\begin{proof}
It is important to observe that the proof follows using exactly the same ideas discussed in the proof of Proposition~\ref{ln}. Therefore, we omit the details.
\end{proof}


\begin{remark}\label{imm}
It is not hard to see that $\Lambda_e(u) = C\Lambda_n(u)$ where $C = (q/p) (p_s^*/p)^{\frac{p-q}{p_s^*-p}}$. Analogously to what was done in \cite{sub}, one can prove that $C \in (0,1)$. Therefore, we omit the details.
\end{remark}

Now, by using some ideas introduced in \cite{Drabek2}, we consider the fibering map $t \mapsto J_{\lambda}(tu)$, $t > 0$, which admits exactly two critical points for each $u \in X$ and $\lambda \in (0, \lambda^*)$.

\begin{proposition}\label{proje}
Assume that $(A)$, $(B_1)$, and $(V)$ hold. Then for each $\lambda \in (0, \lambda^*)$, the fibering map $\phi_u(t) = J_{\lambda}(tu)$, $t > 0$, has exactly two distinct critical points denoted by $0 < t^{n,+}(u) < t_n(u) < t^{n,-}(u)$. Furthermore, we obtain the following statements:
\begin{description}
    \item[(i)] The number $t^{n,+}(u)$ is a local minimum of $\phi_u$. Moreover, $t^{n,+}(u)u \in \mathcal{N}_{\lambda}^+$;
    \item[(ii)] The number $t^{n,-}(u)$ is a local maximum of $\phi_u$. Moreover, $t^{n,-}(u)u \in \mathcal{N}_{\lambda}^-$;
    \item[(iii)] The functions $u \mapsto t^{n,+}(u)$ and $u \mapsto t^{n,-}(u)$ belong to $C^1(U, \mathbb{R})$, where $U = \{u \in X: \lambda < \Lambda_n(u)\}$.
\end{description}
\end{proposition}

\begin{proof}
A similar argument was carried out in the subcritical case (see \cite{sub}), to which we refer the reader for details.
\end{proof}

It is possible to prove, using simple arguments, that the set $\mathcal{E}$ is nonempty, through the following proposition:

\begin{proposition}
Assume that $(A)$, $(B_1)$, and $(V)$ hold. Assume also that $u \in X$. Then, for each $\lambda \in (0, \lambda_*)$, there exist two points $t^{e,+}(u), t^{e,-}(u)$ with $0 < t^{e,+}(u) < t_e(u) < t^{e,-}(u)$ such that $t^{e,+}(u)u,\ t^{e,-}(u)u \in \mathcal{E}$. Furthermore, the functions $u \mapsto t^{e,+}(u)$ and $u \mapsto t^{e,-}(u)$ are $C^1(V, \mathbb{R})$, where $V = \left\{u \in X: \lambda < \Lambda_e(u)\right\}$.
\end{proposition}

\begin{proof}
For the proof, we refer the interested reader to \cite{cho}; the details are omitted.
\end{proof}

\begin{figure}[H]
\centering
\begin{minipage}[b]{0.64\linewidth}
\includegraphics[width=\linewidth]{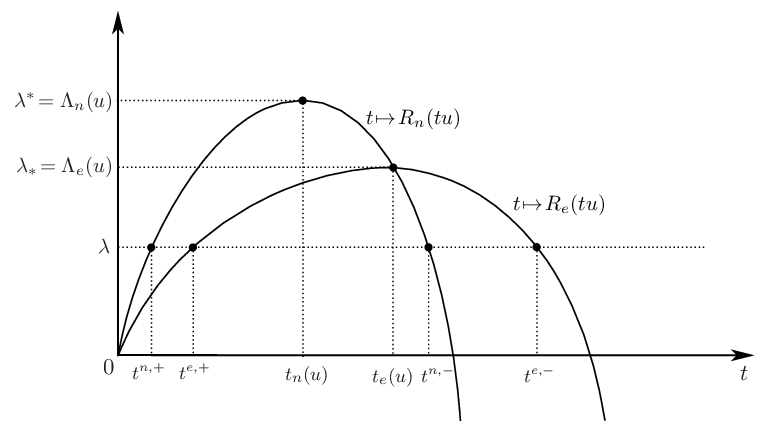}
\end{minipage}
\caption{Projections onto $\mathcal{N}^+_{\lambda}$ and $\mathcal{N}^-_{\lambda}$.}
\label{f3}
\end{figure}

In Figure~\ref{f3}, we illustrate the projections onto the sets $\mathcal{N}_{\lambda}^+$, $\mathcal{N}_{\lambda}^-$ and $\mathcal{E}$ for $\lambda < \lambda_*$.

\subsection{On the Nehari manifold $\mathcal{N}_\lambda$ and the behavior of $J_\lambda$ on $\mathcal{N}_\lambda$}

In this subsection, we establish some useful properties of the Nehari manifold. First, we show that the functional $J_\lambda$, restricted to $\mathcal{N}_\lambda$, is coercive. More precisely, we have the following result.

\begin{proposition}\label{Infer}
Suppose that $(A)$, $(B_1)$, and $(V)$ hold. Then $J_\lambda$ is coercive on $\mathcal{N}_\lambda$; that is, $J_{\lambda}(u) \to \infty$ as $\|u\| \to \infty$ with $u \in \mathcal{N}_\lambda$. Moreover, $J_{\lambda}$ is bounded below by $-C_0 \lambda^{p/(p-q)}$, where $C_0$ is a positive constant.
\end{proposition}

\begin{proof}
Let $u \in \mathcal{N}_\lambda$ be fixed. By definition of $\mathcal{N}_\lambda$, we have
\[
\|u\|^p = \lambda \|u\|_{q,a}^q + \gamma\|u\|_{p_s^*,b}^{p_s^*}.
\]
It follows that
\[
J_{\lambda}(u) = \left( \frac{1}{p} - \frac{1}{p^*_s} \right)\|u\|^p - \left( \frac{1}{q} - \frac{1}{p^*_s} \right)\lambda \|u\|_{q,a}^q, \quad u \in \mathcal{N}_\lambda.
\]
Now, using hypothesis $(B_1)$ and \eqref{sb}, we obtain

\[
J_{\lambda}(u) \geq \left( \frac{1}{p} - \frac{1}{p^*_s} \right)\|u\|^p - \left( \frac{1}{q} - \frac{1}{p^*_s} \right)\lambda C \|u\|^q = \|u\|^p \left[ \left( \frac{1}{p} - \frac{1}{p^*_s} \right) - \left( \frac{1}{q} - \frac{1}{p^*_s} \right)\lambda C \|u\|^{q-p} \right].
\]
Therefore, $J_{\lambda}(u) \to \infty$ as $\|u\| \to \infty$ with $u \in \mathcal{N}_{\lambda}$. 

On the other hand, for each $u \in \mathcal{N}_{\lambda}$, there exists $C > 0$ such that
\begin{align*}
J_{\lambda}(u) &= \left( \frac{1}{p} - \frac{1}{p^*_s} \right) \|u\|^p - \left( \frac{1}{q} - \frac{1}{p^*_s} \right) \lambda \|u\|^q_{q,a} \geq \left( \frac{1}{p} - \frac{1}{p^*_s} \right) \|u\|^p - \left( \frac{1}{q} - \frac{1}{p^*_s} \right) C \lambda \|u\|^q.
\end{align*}
Define the function $\beta: (0, \infty) \to \mathbb{R}$ given by
\[
\beta(t) = \left( \frac{1}{p} - \frac{1}{p^*_s} \right) t^p - \left( \frac{1}{q} - \frac{1}{p^*_s} \right) C \lambda t^q.
\]
Then
\[
\beta'(t) = \left( \frac{p^*_s - p}{p p^*_s} \right) p t^{p-1} - \left( \frac{p^*_s - q}{q p^*_s} \right) \lambda q C t^{q-1}.
\]
Notice that $\beta'(t) = 0$ if and only if 
\[
t = t_0 := \left[ \frac{(p^*_s - q)}{(p^*_s - p)} \lambda C \right]^{\frac{1}{p-q}} > 0.
\]
Furthermore, $\beta'(t) < 0$ for $t < t_0$ and $\beta'(t) > 0$ for $t > t_0$. Hence $t_0$ is the unique global minimum of $\beta$. A direct computation shows that
\[
\beta(t_0) = - \lambda^{\frac{p}{p-q}} C_0,
\]
where $C_0$ is a positive constant which does not depend on $\lambda$ and $\gamma$. Therefore, for $t = \|u\|$, we conclude that $J_{\lambda}(u) \geq - C_0 \lambda^{\frac{p}{p-q}}$ for each $u \in \mathcal{N}_\lambda$. This ends the proof.
\end{proof}

\begin{proposition}\label{combinedresult}
Assume that hypotheses $(A)$, $(B_1)$, and $(V)$ hold. Then, for all $\lambda \in (0, \lambda^*)$, the deduce following assertions:
\begin{description}
    \item[(i)] $\mathcal{N}_\lambda^0 = \emptyset$ and $\mathcal{N}_\lambda$ is a $C^1$-manifold;
    \item[(ii)] $\mathcal{N}_\lambda^-$ is closed and there exists $\zeta > 0$ such that $\|u\| \geq \zeta \gamma^{-1/(p^*_s - p)}$ for all $u \in \mathcal{N}_\lambda^-$;
    \item[(iii)] For all $v \in \mathcal{N}_\lambda^-$, there exists $C > 0$ such that $\|v\|_{p_s^*,b}^{p_s^*} \geq C \gamma^{-1/(p^*_s - p)}$.
\end{description}
\end{proposition}

\begin{proof}
Proof of (i). Assume $\lambda \in (0, \lambda^*)$ and suppose, for contradiction, that there exists $u \in \mathcal{N}^0_{\lambda}$. Then $J'_{\lambda}(u)u = 0$ and $J_{\lambda}''(u)(u, u) = 0$. By Proposition~\ref{P3} and Remark~\ref{o1}, we have
\[
R_n(u) = \lambda \quad \text{and} \quad \frac{d}{dt}R_n(tu)\big|_{t=1} = 0.
\]
Recall that $Q_n(t) = R_n(tu)$ has a unique critical point, namely $t_n(u) = 1$. Consequently,
\[
\lambda < \Lambda_n(u) = R_n(t_n(u)u) = R_n(u) = \lambda,
\]
which is a contradiction. Hence $\mathcal{N}^0_{\lambda} = \emptyset$.

In order to  prove that $\mathcal{N}_{\lambda}$ is a $C^1$-manifold we write $\mathcal{N}_{\lambda} = \varPsi^{-1}\{0\}$ where $\varPsi(u) = J_{\lambda}'(u)u$. Since $\mathcal{N}_{\lambda}^0 = \emptyset$, we have $\varPsi'(u) \neq 0$ for every $u \in \mathcal{N}_{\lambda}$. More precisely, one can take $\varphi = u$ to obtain $\varPsi'(u)u \neq 0$. The Implicit Function Theorem (see \cite{Dra}) implies that $\mathcal{N}_{\lambda}$ is a $C^1$-manifold. This proves (i).

We now prove (ii). Let $v \in \mathcal{N}_{\lambda}^-$ be fixed. It is easy to see that 
\[
J'_{\lambda}(v)v = \|v\|^p - \lambda \|v\|_{q,a}^q - \gamma\|v\|_{p_s^*,b}^{p_s^*} = 0, \,\,
J''_{\lambda}(v)(v, v) = p\|v\|^p - \lambda q \|v\|_{q,a}^q - p_s^* \gamma\|v\|_{p_s^*,b}^{p_s^*} < 0.
\]
From these identities, we infer that
\[
(p - q) \|v\|^p \leq (p_s^* - q)\gamma \|v\|_{p_s^*,b}^{p_s^*}.
\]
Using the definition of $S_b$, we obtain
\[
\|v\|^p \leq \frac{(p_s^* - q)}{(p - q)} \gamma S_b^{-p_s^*/p} \|v\|^{p_s^*}.
\]
Hence,
\[
\|v\| \geq \left[ \frac{(p - q)}{(p_s^* - q)\gamma} S_b^{p_s^*/p} \right]^{\frac{1}{p_s^* - p}} = \zeta \gamma^{-1/(p^*_s - p)} > 0.
\]
Thus $\|v\| \geq \zeta \gamma^{-1/(p^*_s - p)}$ holds for all $v \in \mathcal{N}_{\lambda}^-$. To see that $\mathcal{N}_{\lambda}^-$ is closed, we take a sequence $(v_k) \subset \mathcal{N}_{\lambda}^-$ such that $v_k \to v$ in X for some $v \in X$. Since $J_\lambda$ is $C^1$, we have $J'_{\lambda}(v_k)v_k \to J'_{\lambda}(v)v = 0$ and $J''_{\lambda}(v_k)(v_k, v_k) \to J''_{\lambda}(v)(v, v) \leq 0$. Moreover, $\|v_k\| \to \|v\| \geq \zeta$. As a consequence, $v \in \mathcal{N}_{\lambda}^- \cup \mathcal{N}_{\lambda}^0$. However, $\mathcal{N}_{\lambda}^0 = \emptyset$ which implies that $v \in \mathcal{N}_{\lambda}^-$. Hence $\mathcal{N}_{\lambda}^-$ is closed. This proves (ii).

We now proceed to prove (iii). Let $v \in \mathcal{N}_{\lambda}^-$ be fixed. From the inequality in (ii), we have
\[
(p - q) \|v\|^p - (p_s^* - q)\gamma \|v\|_{p_s^*,b}^{p_s^*} < 0.
\]
Recall also that $\|v\| \geq \zeta \gamma^{-1/(p^*_s - p)}$ holds for each $v \in \mathcal{N}_\lambda^-$. It follows that
\[
\|v\|_{p_s^*,b}^{p_s^*} \geq \frac{p - q}{(p_s^* - q)\gamma} \|v\|^p \geq \frac{p - q}{(p_s^* - q)\gamma} \zeta ^p \gamma^{-1/(p^*_s - p)} = C \gamma^{-p^*_s/(p^*_s - p)} > 0.
\]
Notice also that $C > 0$ does not depend on $\lambda$ and $\gamma$. The desired result follows from the last estimate.
\end{proof}


\begin{proposition}\label{sinal1}
Suppose that $(A)$, $(B_1)$, and $(V)$ are satisfied. Then, for each $\lambda \in (0, \lambda^*)$, $c_{\mathcal{N}^-_{\lambda}}$ satisfies the following statements:
\begin{description}
\item[(i)] For each $\lambda \in (0, \lambda_*]$ we have $c_{\mathcal{N}^-_{\lambda}} \geq 0$;
\item[(ii)] For each $\lambda \in (\lambda_*, \lambda^*)$ we have $c_{\mathcal{N}^-_{\lambda}} < 0$.
\end{description}
\end{proposition}

\begin{proof}
We first prove item (i). To this end, let $v \in \mathcal{N}^-_{\lambda}$ be fixed. Observe that for each $\lambda \in (0,\lambda_*]$ we have $t^{n,-}(v) \geq t_e(v)$ (see \cite[Proposition 3.9]{sub}). In view of Remark~\ref{O30} we obtain
\[
\lambda = R_n(t^{n,-}(v)v) = R_n(v) \leq R_e(v).
\]
Hence, by Remark~\ref{o1} that $J_{\lambda}(v) \geq 0$. Consequently,
\[
c_{\mathcal{N}^-_{\lambda}} \geq 0 \quad \text{for all} \,\, \lambda \in (0,\lambda_*].
\]

Now we turn to the proof of item (ii). Let $w \in X$ be the function that attains $\lambda_*$, whose existence is guaranteed by Proposition~\ref{le}. Then
\[
\lambda_* = \Lambda_e(w) = R_e(t_e(w)w) < \lambda.
\]
The last inequality implies that $t^{n,-}(w) \in (0,t_e(w))$. Applying Remark~\ref{O30} again, we obtain
\[
R_e(t^{n,-}(w)w) < R_n(t^{n,-}(w)w) = \lambda.
\]
Therefore, by Remark~\ref{o1}, $J_{\lambda}(t^{n,-}(w)w) < 0$. Since
\[
c_{\mathcal{N}^-_{\lambda}} = \inf_{u \in \mathcal{N}^-_{\lambda}} J_{\lambda}(u),
\]
we conclude that $c_{\mathcal{N}^-_{\lambda}} < 0$, as desired.
\end{proof}

\begin{proposition}\label{sinaln+}
Suppose that $(A)$, $(B_1)$, and $(V)$ are satisfied. Assume that $u \in \mathcal{N}^+_{\lambda}$. Then $c_{\mathcal{N}^+_{\lambda}} < 0$ for all $\lambda > 0$.
\end{proposition}
\begin{proof}
The proof can be found in \cite{sub}. Here, we omit the details.
\end{proof}

\begin{proposition}\label{n++}
Suppose that $\lambda \in (0,\lambda^*)$. Assume that $(u_k) \subset \mathcal{N}_{\lambda}^+$ is a minimizing sequence for $J_\lambda$. Then there exists a number $C > 0$ such that
\[
\liminf_{k\to\infty} \|u_k\| \geq -c_{\mathcal{N}_{\lambda}^+} \frac{p_s^* q}{(p_s^*-q)\lambda C \|a\|_{\tilde{q}}} > 0.
\]
\end{proposition}
\begin{proof}
The proof of this result can be found in \cite{sub}. The details are omitted.
\end{proof}

\begin{proposition}\label{N1}
Suppose that $(A)$, $(B_1)$, and $(V)$ hold. Let $u \in \mathcal{N}^+_{\lambda}$ be fixed. Then $\|u\| \to 0$ as $\lambda \to 0$ uniformly with respect to $\gamma$.
\end{proposition}
\begin{proof}
Let $u \in \mathcal{N}^+_{\lambda}$ be fixed. Then $J_{\lambda}'(u)u = 0$ and $J_{\lambda}''(u)(u,u) > 0$. In view of the last assertion together with Remark~\ref{remark1} and \eqref{sb}, we obtain
\[
(p_s^* - p)\|u\|^p \leq \lambda (p_s^* - q)\|u\|^q_{q,a} \leq \lambda C_2 \|u\|^q.
\]
Hence, $\|u\| \leq C_3 \lambda^{\frac{1}{p-q}}$. It follows that $\|u\| \to 0$ as $\lambda \to 0$ uniformly in $\gamma$.
\end{proof}

\begin{proposition}
Assume that $(A)$, $(B_1)$, and $(V)$ hold. Suppose further that there exists $u \in \mathcal{N}^+_\lambda$ such that $J_{\lambda}(u) = c_{\mathcal{N}^+_\lambda}$. Then $c_{\mathcal{N}^+_\lambda} \to 0$ as $\lambda \to 0$.
\end{proposition}
\begin{proof}
Let $u \in \mathcal{N}^+_\lambda$ be a fixed function such that $J_{\lambda}(u) = c_{\mathcal{N}^+_\lambda}$. Then
\[
c_{\mathcal{N}^+_{\lambda}} = J_{\lambda}(u) - \frac{1}{p_s^*} J'_{\lambda}(u)u
= \left(\frac{1}{p} - \frac{1}{p_s^*}\right)\|u\|^p + \lambda\left(-\frac{1}{q} + \frac{1}{p_s^*}\right)\|u\|^q_{q,a}.
\]
Using assumptions $(A)$ and $(B_1)$ and arguing as in Remark~\ref{remark1}, we deduce that
\[
c_{\mathcal{N}^+_{\lambda}} \geq \left(\frac{p_s^* - p}{p p_s^*}\right)\|u\|^p + \lambda \left(\frac{q - p_s^*}{q p_s^*}\right) S_b^{-\frac{q}{p}} \|u\|^q.
\]
By Proposition~\ref{N1}, we infer that $$\lim_{\lambda \to 0} c_{\mathcal{N}^+_{\lambda}} \geq 0.$$
On the other hand, by using Proposition~\ref{sinaln+}, we know that $$\displaystyle \lim_{\lambda \to 0} c_{\mathcal{N}^+_{\lambda}} \leq 0.$$ Therefore, $c_{\mathcal{N}^+_\lambda} \to 0$ as $\lambda \to 0$ where the limit is uniformly in $\gamma$. This completes the proof.
\end{proof}

\begin{proposition}\label{crit} 
Suppose that $(A)$, $(B_1)$, and $(V)$ hold. Let $u$ be a local minimum point for $J_{\lambda}$ on $\mathcal{N}_{\lambda}$. Then $u$ is a critical point of $J_{\lambda}$ on $X$ provided that $\lambda \in (0, \lambda^*)$.    
\end{proposition}
\begin{proof}
The proof can be found in \cite{cho, sub}. We omit the details.    
\end{proof}

In the next section, due to the lack of compactness caused by the critical exponent $p_s^*$, the unbounded domain $\mathbb{R}^N$, and the concave–convex nonlinearities, we cannot ensure that a direct minimization process on $\mathcal{N}_\lambda^\pm$ yields critical points. Therefore, we employ Ekeland's variational principle to obtain Palais–Smale sequences at the levels $c_{\mathcal{N}_\lambda^\pm}$. The existence of such sequences is established in the propositions below. The Palais-Smale sequence depends on the parameters $\lambda$ and $\gamma$.

\section{Existence of a $(PS)_c$ sequence on $\mathcal{N}_\lambda^-$ and $\mathcal{N}_\lambda^+$} \label{secao3}

\begin{definition}
Let $J_{\lambda}: X \to \mathbb{R}$ be a functional defined on a Banach space $X$. A sequence $(u_k) \subset X$ is said to be a \textit{Palais–Smale sequence} at level $c$, denoted by $(PS)_c$, if it satisfies the following conditions:
\begin{equation*}
  J_{\lambda}(u_k) = c + o_k(1), \,\, J'_{\lambda}(u_k) = o_k(1) \,\,  \mbox{in} \,\, X^* \, \, \mbox{as} \,\, k \to \infty.   
\end{equation*}
\end{definition}

\begin{definition}[Palais–Smale Condition]
The functional $J_{\lambda}: X \to \mathbb{R}$ is said to satisfy the \textit{Palais–Smale condition} at level $c$, denoted by $(PS)_c$-condition, if every $(PS)_c$ sequence has a strongly convergent subsequence in $X$.
\end{definition}


\begin{proposition}[Existence of a $(PS)_{c_{\mathcal{N}^+_{\lambda}}}$ sequence]\label{n+ps}
Suppose that $(A)$, $(B_1)$, and $(V)$ hold. Then there exist constants $\gamma_0 > 0$ sufficiently small and $\gamma_1 > 0$ sufficiently large such that, for every $\gamma \in (0,\gamma_0) \cup (\gamma_1, \infty)$ and $\lambda \in (0,\lambda^*)$, there exists a sequence $(u_k) \subset \mathcal{N}_\lambda^+$ which is a $(PS)_{c_{\mathcal{N}_\lambda^+}}$ sequence for $J_\lambda$.
\end{proposition}

\begin{proof}
To begin with, we apply Ekeland's variational principle (it is well known that this principle provides a powerful tool for obtaining minimizing sequences; see \cite[Theorem 7.4.19]{Dra}) to the functional $J_\lambda$ restricted to $\overline{\mathcal{N}_{\lambda}^+}$. Consequently, there exists a sequence $(u_k) \subset \overline{\mathcal{N}_{\lambda}^+}$ such that
\begin{equation}\label{psn+}
J_{\lambda}(u_k) = c_{\mathcal{N}_\lambda^+} + o_k(1) \quad \text{and} \quad J_{\lambda}(u_k) - J_{\lambda}(v) \leq \frac{1}{k} \|v - u_k\|, \quad v \in \overline{\mathcal{N}_{\lambda}^+}.
\end{equation}
It is worth mentioning $\overline{\mathcal{N}^+_{\lambda}} = \mathcal{N}^+_{\lambda} \cup \{0\}$ (see \cite{ed}). Notice that $\|u_k\| \geq d > 0$ (see Proposition~\ref{n++}). Hence, $u_k \neq 0$ for all $k$. Then $u_k \in \mathcal{N}^+_{\lambda}$ for each $k \in \mathbb{N}$.

Now, let $v = t^{n,+}(u_k + s\varphi)(u_k + s\varphi) \in \mathcal{N}^+_{\lambda}$, with $\varphi \in X$ and $\varphi \neq 0$. Using \eqref{psn+}, we obtain
\[
\frac{1}{k} \frac{\|v - u_k\|}{s} = \frac{1}{k} \frac{\| t^{n,+}(u_k + s\varphi)(u_k + s\varphi) - u_k \|}{s} \geq \frac{J_{\lambda}(u_k) - J_{\lambda}(t^{n,+}(u_k + s\varphi)(u_k + s\varphi))}{s}.
\]
Letting $s \to 0$ and applying L'H\^{o}pital's rule to the right-hand side in the estimate just above, we conclude that
\[
\frac{1}{k} \lim_{s \to 0} \frac{\| t^{n,+}(u_k + s\varphi)(u_k + s\varphi) - u_k \|}{s} \geq -J'_{\lambda}(t^{n,+}(u_k)u_k) \big( (t^{n,+})'(u_k)\varphi u_k + t^{n,+}(u_k)\varphi \big).
\]
Notice also that $u_k \in \mathcal{N}_{\lambda}^+$ which implies that $t^{n,+}(u_k) = 1$. In view of the above estimates, we deduce that 
\begin{equation}\label{eq:ineq1}
-\frac{1}{k} \lim_{s \to 0} \frac{\| t^{n,+}(u_k + s\varphi)(u_k + s\varphi) - u_k \|}{s} \leq J'_{\lambda}(u_k)\varphi.
\end{equation}

On the other hand, we observe that
\[
\|u\| = \left( [u]^p + \int_{\mathbb{R}^N} V(x) |u|^p \, dx \right)^{\frac{1}{p}}.
\]
Consequently,
\[
\frac{d}{dt} \|u_t\| = \frac{1}{p} \left( [u_t]^p + \int_{\mathbb{R}^N} V(x) |u_t|^p \, dx \right)^{\frac{1-p}{p}} \frac{d}{dt} \left( [u_t]^p + \int_{\mathbb{R}^N} V(x) |u_t|^p \, dx \right).
\]
In view of \eqref{eq:ineq1} we obtain that 
\[
J'_{\lambda}(u_k)\varphi \geq -\frac{1}{k} \lim_{s \to 0} 
\frac{ p \left\langle 
 t^{n,+}(u_k + s\varphi)(u_k + s\varphi)-u_k, \,
(t^{n,+})'(u_k + s\varphi)(\varphi)(u_k + s\varphi) + t^{n,+}(u_k + s\varphi)\varphi
\right\rangle
}{
p \left\| u_k - t^{n,+}(u_k + s\varphi)(u_k + s\varphi) \right\|^{p-1}
}.
\]
Recall that
\[
\langle u, v \rangle = \iint_{\mathbb{R}^{2N}} \frac{|u(x)-u(y)|^{p-2}}{|x-y|^{N+sp}} (u(x)-u(y))(v(x)-v(y)) \,dx\,dy + \int_{\mathbb{R}^N} V(x) |u|^{p-2} u v \,dx.
\]
It is not difficult to show that $(u_k)$ is bounded, see Proposition \ref{Infer}. By H\"older's inequality with exponents $p/(p-1)$ and $p$, we obtain
\[
\iint_{\mathbb{R}^{2N}} 
\frac{|v(x) - v(y)|}{|x - y|^{\frac{N + sp}{p}}} 
\frac{|u_k(x) - u_k(y)|^{p-1}}{|x - y|^{(N + sp)(1 - \frac{1}{p})}} 
\, dx \, dy \leq [u_k]^{p-1}[v] \leq \|u_k\|^{p-1}\|v\|.
\]
Similarly,
\[
\int_{\mathbb{R}^N} V(x) |u_k|^{p-1} v \, dx \leq \|u_k\|^{p-1}\|v\|.
\]
Hence, putting all these estimates together, we infer that 
\begin{align*}
J'_{\lambda}(u_k)\varphi &\geq \frac{-C}{k} \lim_{s\to 0} \frac{ \|u_k - t^{n,+}(u_k + s\varphi)(u_k + s\varphi)\|^{p-1} \| (t^{n,+})'(u_k + s\varphi)\varphi (u_k + s\varphi) + t^{n,+}(u_k + s\varphi)\varphi \| }{ \|u_k - t^{n,+}(u_k + s\varphi)(u_k + s\varphi)\|^{p-1} } \\
&= \frac{-C}{k} \lim_{s\to 0} \| (t^{n,+})'(u_k + s\varphi)\varphi (u_k + s\varphi) + t^{n,+}(u_k + s\varphi)\varphi \| \\
&\geq \frac{-C}{k} |(t^{n,+})'(u_k)\varphi| \|u_k\| - \frac{C}{k} \|\varphi\|
\end{align*}
holds for some constant $C > 0$.

From now on, we prove that $|(t^{n,+})'(u_k)\varphi|$ is bounded. Notice that
\[
R_n(t^{n,+}(u_k)u_k) = \lambda.
\]
As a consequence,
\[
R_n'(t^{n,+}(u_k)u_k)(t^{n,+})'(u_k)\varphi + R_n'(t^{n,+}(u_k)u_k)t^{n,+}(u_k)\varphi = 0.
\]
The last identity also implies that 
\[
(t^{n,+})'(u_k)\varphi = 
-\frac{R_n'(t^{n,+}(u_k)u_k) t^{n,+}(u_k)\varphi}
{R_n'(t^{n,+}(u_k)u_k) u_k}.
\]
Once again $t^{n,+}(u_k) = 1$ which says that 
\begin{equation}\label{tn'}
|(t^{n,+})'(u_k)\varphi| = 
\frac{|R_n'(u_k)\varphi|}{|R_n'(u_k)u_k|}.
\end{equation}
Furthermore, a direct computation gives
\[
R_n'(u_k)\varphi = C_p \left[
\dfrac{p \langle u_k, \varphi \rangle
- p_s^*\gamma \displaystyle\int_{\mathbb{R}^N} b(x) |u_k|^{p_s^*-2} u_k \varphi \, dx}
{\|u_k\|_{q,a}^{q}} -
\dfrac{\big( \|u_k\|^{p} - \gamma \|u_k\|_{p_s^*,b}^{p_s^*} \big) q
 \displaystyle\int_{\mathbb{R}^N} a(x) |u_k|^{q-2} u_k \varphi \, dx}{\|u_k\|_{q,a}^{2q}}
\right].
\]
Consequently,
\begin{align}\label{tn'1}
|R_n'(u_k)\varphi| \leq C_p\left[\dfrac{\|u_k\|^{p-1}\|\varphi\|+p_s^*\gamma\|b\|_{\infty}\|u_k\|_{p_s^*}^{p_s^*-1}\|\varphi\|_{p^*_s}}{\|u_k\|_{q,a}^q}
+ \dfrac{\lambda q \displaystyle\int_{\mathbb{R}^N} a(x)|u_k|^{q-1}|\varphi|\,dx}{\|u_k\|_{q,a}^{q}}\right].
\end{align}

Now, by using H\"older's inequality with exponents $\frac{p_s^*}{p_s^*-q}, p^*_s$ and $\frac{p_s^*}{q-1}$, we obtain
\begin{align}\label{tn'3}
\int_{\mathbb{R}^N} a(x)|u_k|^{q-1}|\varphi|\,dx
&\leq \int_{\mathbb{R}^N}\frac{a(x)}{(b(x))^{q/p_s^*}} (b(x))^{q/p_s^*} |u_k|^{q-1}|\varphi|\,dx \nonumber \\
&\leq \left(\int_{\mathbb{R}^N} \frac{a(x)^{\frac{p_s^*}{p_s^*-q}}}{b(x)^{\frac{q}{p_s^*-q}}}\,dx\right)^{\frac{p_s^*-q}{p_s^*}}
\left(\int_{\mathbb{R}^N} b(x)^{\frac{q}{q-1}} |u_k|^{p_s^*}\,dx\right)^{\frac{q-1}{p_s^*}} \|\varphi\|_{p_s^*} \nonumber \\
&\leq C \|b\|_{\infty}^{q/p_s^*} \|u_k\|_{p_s^*}^{q-1} \|\varphi\| \leq C_1 \|\varphi\|.
\end{align}
Moreover, we mention that
\begin{align}\label{tn'4}
R_n'(u_k)u_k = \dfrac{p\|u_k\|^p - p_s^*\gamma \|u_k\|_{p_s^*,b}^{p_s^*} - \lambda q\|u_k\|_{q,a}^q}{\|u_k\|_{q,a}^q}.
\end{align}
Combining \eqref{tn'}, \eqref{tn'1}, \eqref{tn'3}, and \eqref{tn'4}, we obtain a positive constant $D$ such that
\[
|(t^{n,+})'(u_k)\varphi| \leq \dfrac{D}{p\|u_k\|^p - p_s^*\gamma \|u_k\|_{p_s^*,b}^{p_s^*} - \lambda q\|u_k\|_{q,a}^q}
= \dfrac{D}{J''_{\lambda}(u_k)(u_k,u_k)}, \quad u_k \in \mathcal{N}_{\lambda}^+.
\]

At this stage, we shall prove that there exists $\mathcal{A} > 0$ such that $J''_{\lambda}(u_k)(u_k,u_k) > \mathcal{A}$ as $k \to \infty$. Suppose, by contradiction, that
$
J''_{\lambda}(u_k)(u_k,u_k) = o_k(1),
$
that is,
\[
p\|u_k\|^p - \gamma p_s^* \|u_k\|_{p_s^*,b}^{p_s^*} - q\lambda\|u_k\|_{q,a}^q = o_k(1).
\]
By Proposition~\ref{sinaln+} and the fact that $J'_{\lambda}(u_k)u_k = 0$, we deduce that
\begin{align}\label{aaa}
 0 > c_{\mathcal{N}^+_{\lambda}} =  J_{\lambda}(u_k) - \frac{1}{p_s^*} J'_{\lambda}(u_k)u_k + o_k(1) = \left(\frac{1}{p} - \frac{1}{p_s^*}\right)\|u_k\|^p + \lambda\left(-\frac{1}{q} + \frac{1}{p_s^*}\right)\|u_k\|_{q,a}^q + o_k(1).
\end{align}
Thus, for sufficiently large $k$, we see that
\[
\left(\frac{1}{p} - \frac{1}{p_s^*}\right)\|u_k\|^p \leq \lambda \left(\frac{1}{q} - \frac{1}{p_s^*}\right)\|u_k\|_{q,a}^q.
\]
Using $(A)$ and $(B_1)$, it follows that
\begin{equation}\label{u1}
\|u_k\| \leq C \lambda^{\frac{1}{p-q}}, \quad \text{where } C = C(p,q,p_s^*,S_b).
\end{equation}
On the other hand, since $J''_{\lambda}(u_k)(u_k,u_k) = o_k(1)$, we obtain
\begin{align}\label{u2}
(p-q)\|u_k\|^p &= \gamma(p_s^* - q)\|u_k\|_{p_s^*,b}^{p_s^*} + o_k(1),\\
\label{u22}
\lambda(p_s^* - q)\|u_k\|_{q,a}^q &= (p_s^* - p)\|u_k\|^p + o_k(1).
\end{align}
From \eqref{u2} we deduce that
\begin{equation}\label{u3}
\|u_k\| \geq \left(\frac{1}{\mathcal{C}_0\gamma} + \frac{o_k(1)}{\|u_k\|^p}\right)^{\frac{1}{p_s^* - p}}.
\end{equation}

We claim that $\displaystyle \lim_{k \to \infty} \frac{o_k(1)}{\|u_k\|^p} = 0$. Indeed, assuming $\|u_k\| \to 0$, we observe that \eqref{u2} implies $\|u_k\|_{p_s^*,b}^{p_s^*} \to 0$. Moreover,  \eqref{u22} says that $\|u_k\|_{q,a}^q \to 0$. Consequently,
\[
0 > c_{\mathcal{N}^+_{\lambda}} = \lim_{k \to \infty} J_{\lambda}(u_k) = 0,
\]
a contradiction. Hence there exists $\zeta_1 > 0$ such that $\|u_k\| \geq \zeta_1$, see Proposition \ref{n++}. The proof of claim follows. Using the claim just above and \eqref{u3}, we infer that
\begin{equation}\label{u4}
\liminf_{k \to \infty} \|u_k\| \geq \mathcal{C}_1 \gamma^{-\frac{1}{p_s^* - p}}.
\end{equation}
From \eqref{aaa} and \eqref{u22}, we have
\[
c_{\mathcal{N}^+_{\lambda}} = -\frac{(p_s^* - p)}{p_s^* p q}(p-q)\|u_k\|^p + o_k(1).
\]
Combining this with \eqref{u1} yields
\begin{equation}\label{u6}
c_{\mathcal{N}^+_{\lambda}} \geq - \mathcal{C}_2 \lambda^{\frac{p}{p-q}}.
\end{equation}
Similarly, from \eqref{aaa} and \eqref{u22} we also obtain
\[
c_{\mathcal{N}^+_{\lambda}} = - \mathcal{C}_3 \lambda \|u_k\|_{q,a}^q + o_k(1).
\]
In view of Proposition~\ref{aq}, there exists $u \in X$ such that $u_k \rightharpoonup u$ in $X$. Hence
\begin{equation}\label{u7}
- \mathcal{C}_2 \lambda^{\frac{p}{p-q}} \leq c_{\mathcal{N}^+_{\lambda}} = - \mathcal{C}_3 \lambda \|u\|_{q,a}^q.
\end{equation}
Clearly $u \neq 0$ due to the fact that $c_{\mathcal{N}^+_{\lambda}} < 0$. From \eqref{u2} and \eqref{u4}, we obtain
\[
\mathcal{C}_1(p-q)\gamma^{-\frac{p}{p_s^* - p}} \leq \gamma(p_s^* - p)\|u_k\|_{p_s^*,b}^{p_s^*} + o_k(1).
\]
Therefore, for all sufficiently large $k$,
\[
\|u_k\|_{p_s^*,b} \geq \mathcal{C}_4 \gamma^{-\frac{1}{p_s^* - p}}.
\]
In light of Proposition~\ref{dom}, $\lim_{r \to (p_s^*)^{-}} \|u_k\|_{r,b} = \|u_k\|_{p_s^*,b}$. Hence, for $r$ sufficiently close to $p_s^*$, we infer that
\begin{equation}\label{u8}
\|u_k\|_{r,b} \geq \frac{\mathcal{C}_4}{2} \gamma^{-\frac{1}{p_s^* - p}}.
\end{equation}
At this stage, by the interpolation inequality, we see that
\begin{equation}\label{u9}
\|u_k\|_{r,b} \leq \|u_k\|_{q,b}^{\theta} \|u_k\|_{p_s^*,b}^{1-\theta}, \quad \theta \in (0,1).
\end{equation}
Moreover, by hypothesis $(B_2)$, we also deduce that
\[
\|u_k\|_{q,b}^q = \int_{\mathbb{R}^N} b(x)|u_k|^q dx = \int_{\mathbb{R}^N} a(x)|u_k|^q \frac{b(x)}{a(x)} dx \leq \left\|\frac{b}{a}\right\|_{\infty} \|u_k\|_{q,a}^q.
\]
Combining this estimate with \eqref{u9} and \eqref{u8}, we obtain
\[
\mathcal{C}_5 \gamma^{-\frac{1}{p_s^* - p}} \leq \tilde{\mathcal{C}} \|u_k\|_{q,a}^{\theta} \|u_k\|_{p_s^*,b}^{1-\theta}.
\]
Using \eqref{sb} and \eqref{u1}, we show that
\[
\|u_k\|_{q,a} \geq \mathcal{C}_6 \gamma^{-\frac{1}{\theta(p_s^* - p)}} \lambda^{-\frac{1-\theta}{\theta(p-q)}}.
\]
Passing to the limit as $k \to \infty$, we obtain
\begin{equation}\label{u10}
\|u\|_{q,a} \geq \mathcal{C}_6 \gamma^{-\frac{1}{\theta(p_s^* - p)}} \lambda^{-\frac{1-\theta}{\theta(p-q)}}.
\end{equation}
From \eqref{u4} and \eqref{u10} we deduce that
\[
- \mathcal{C}_2 \lambda^{\frac{p}{p-q}} \leq - \mathcal{C}_3 \lambda \mathcal{C}_6 \gamma^{-\frac{q}{\theta(p_s^* - p)}} \lambda^{-\frac{q(1-\theta)}{\theta(p-q)}},
\]
which simplifies to
\begin{equation}\label{eq11}
- \mathcal{C}_2 \leq - \mathcal{C}_7 \lambda^{-\frac{q}{p-q} - \frac{q(1-\theta)}{\theta(p-q)}} \gamma^{-\frac{q}{\theta(p_s^* - p)}}.
\end{equation}

Now, we show that \eqref{eq11} leads to a contradiction in two distinct cases.

\noindent\textbf{Case 1:} $0 < \gamma < 1$. Recall that $\lambda^* = \mathcal{C}\gamma^{-\frac{p-q}{p_s^* - p}}$ (see Proposition~\ref{ln}). Define $\lambda_{\varepsilon} = \mathcal{C} \gamma^{-\frac{(1-\varepsilon)(p-q)}{p_s^* - p}}$. It is clear that $\lambda_{\varepsilon} < \lambda^*$ for all $\varepsilon \in (0,1)$ and $\lambda_{\varepsilon} \to \lambda^*$ as $\varepsilon \to 0$. For a fixed $\lambda \in (0,\lambda^*)$, choose $\varepsilon_0 > 0$ such that $\lambda < \lambda_{\varepsilon} < \lambda^*$ for all $\varepsilon \in (0,\varepsilon_0)$. Substituting $\lambda_{\varepsilon}$ into \eqref{eq11} we have
\[
- \mathcal{C}_2 < - \mathcal{C}_8 \gamma^{-\frac{q\varepsilon}{\theta(p_s^* - p)}}.
\]
Thus, for $\gamma < \gamma_0 := \min\left\{1, \left(\frac{\mathcal{C}_8}{2\mathcal{C}_2}\right)^{\frac{\theta(p_s^* - p)}{q\varepsilon}}\right\}$, we obtain a contradiction.

\noindent\textbf{Case 2:} $\gamma > 1$. Define $\tilde{\lambda}_{\varepsilon} = \mathcal{C} \gamma^{-\frac{(p-q)(1+\varepsilon)}{p_s^* - p}}$. Then $\tilde{\lambda}_{\varepsilon} < \lambda^*$ for all $\varepsilon > 0$. Substituting into \eqref{eq11} yields
\[
- \mathcal{C}_2 \leq - \mathcal{C}_8 \gamma^{\frac{q\varepsilon}{\theta(p_s^* - p)}}.
\]
Taking $\gamma > \gamma_1 := \max\left\{1, \left(\frac{2\mathcal{C}_2}{\mathcal{C}_8}\right)^{\frac{\theta(p_s^* - p)}{q\varepsilon}}\right\}$, we obtain a contradiction. Therefore, there exists $\mathcal{A} > 0$ such that $J''_{\lambda}(u_k)(u_k,u_k) \geq \mathcal{A} > 0$ for all $k \in \mathbb{N}$, which establishes the existence of a $(PS)_{c_{\mathcal{N}^+_{\lambda}}}$ sequence.
\end{proof}

\begin{proposition}[Existence of a $(PS)_{c_{\mathcal{N}^-_{\lambda}}}$ sequence]\label{ps-}
Suppose that $(A)$, $(B_1)$, and $(V)$ hold.

\begin{description}
\item[(i)] If $\lambda \in (0,\lambda_*]$, then for every $\gamma>0$ there exists a sequence 
$(v_k)\subset \mathcal{N}_\lambda^-$ which is a $(PS)_{c_{\mathcal{N}_\lambda^-}}$ sequence for $J_\lambda$.
\item[(ii)] If $\lambda \in (\lambda_*,\lambda^*)$, then there exist $\gamma_0>0$ sufficiently small and $\gamma_1>0$ sufficiently large such that, for every $\gamma \in (0,\gamma_0)\cup(\gamma_1, \infty)$, there exists a sequence $(v_k)\subset \mathcal{N}_\lambda^-$ which is a $(PS)_{c_{\mathcal{N}_\lambda^-}}$ sequence for $J_\lambda$.
\end{description}
\end{proposition}

\begin{proof}
To begin with, we apply Ekeland's variational principle (see \cite[Theorem 7.4.19]{Dra}) to $J_\lambda$ restricted to $\mathcal{N}_{\lambda}^-$. It follows that there exists a sequence $(v_k) \subset \mathcal{N}_{\lambda}^-$ such that
\begin{equation}\label{eq:ineq}
J_{\lambda}(v_k)= c_{\mathcal{N}_\lambda^-}+o_k(1) \quad \text{and} \quad J_{\lambda}(v_k) - J_{\lambda}(\varphi) \leq \frac{1}{k} \|\varphi - v_k\|, \quad  \varphi \in \mathcal{N}_{\lambda}^-.
\end{equation}
Using the same arguments as in Proposition~\ref{n+ps}, we see that the existence of the desired sequence will follow once we prove
$
J_{\lambda}''(v_k)(v_k, v_k) \leq -\beta,
$
for some $\beta > 0$. Suppose, for contradiction, that
$
J''_{\lambda}(v_k)(v_k, v_k) = o_k(1),
$
that is,
\[
p\|v_k\|^p - \gamma p_s^* \|v_k\|_{p_s^*,b}^{p_s^*} - q\lambda\|v_k\|_{q,a}^q = o_k(1).
\]
Notice that
\begin{align*}
J''_{\lambda}(v_k)(v_k, v_k) &= J''_{\lambda}(v_k)(v_k, v_k) - q J'_{\lambda}(v_k)v_k = (p - q)\|v_k\|^p + \gamma(-p_s^* + q)\|v_k\|_{p_s^*,b}^{p_s^*}.
\end{align*}
Hence,
\begin{equation}\label{eq111}
\gamma\|v_k\|_{p_s^*,b}^{p_s^*} = \frac{p - q}{p_s^* - q}\|v_k\|^p + o_k(1).
\end{equation}
Now, we consider two distinct cases.

\noindent\textbf{Case 1:} $\lambda \in (0,\lambda_*]$. In this case, Proposition~\ref{sinal1} gives $c_{\mathcal{N}_\lambda^-} \geq 0$. Moreover, we also have $\|v_k\| \geq \zeta \gamma^{-1/(p_s^*-p)} > 0$. Using the identity
\[
J_{\lambda}(v_k) - \frac{1}{q} J'_{\lambda}(v_k)v_k
= \left(\frac{1}{p} - \frac{1}{q}\right)\|v_k\|^p
+ \gamma\left(\frac{1}{q} - \frac{1}{p_s^*}\right)\|v_k\|_{p_s^*,b}^{p_s^*},
\]
together with the fact that $J'_{\lambda}(v_k)v_k = 0$, we obtain
\[
0 \leq c_{\mathcal{N}_\lambda^-}
= \left(\frac{1}{p} - \frac{1}{q}\right)\|v_k\|^p
+ \gamma\left(\frac{1}{q} - \frac{1}{p_s^*}\right)\|v_k\|_{p_s^*,b}^{p_s^*} + o_k(1).
\]
Substituting \eqref{eq111} into the above inequality yields
\begin{align*}
0 &\leq
\left(\frac{1}{p} - \frac{1}{q}\right)\|v_k\|^p
+ \left(\frac{1}{q} - \frac{1}{p_s^*}\right) \frac{p-q}{p_s^*-q}\|v_k\|^p + o_k(1) \\[1.5ex]
&= \|v_k\|^p \left(\frac{p-q}{q}\right)\left(-\frac{1}{p} + \frac{1}{p_s^*}\right) + o_k(1).
\end{align*}
Consequently, we deduce that $\|v_k\| \to 0$ as $k \to \infty$. Therefore, 
\[
0 \leq \lim_{k\to\infty} c_{\mathcal{N}_\lambda^-} < 0,
\]
which is a contradiction. Hence, there exists $\beta > 0$ such that $J_{\lambda}''(v_k)(v_k, v_k) \leq -\beta < 0$. This proves (i).

\noindent\textbf{Case 2:} $\lambda \in (\lambda_*,\lambda^*)$. In view of Proposition~\ref{sinal1}, we have $c_{\mathcal{N}^-_{\lambda}} < 0$. Arguing as in Proposition~\ref{n+ps}, we conclude that $J_{\lambda}''(v_k)(v_k, v_k) \leq -\beta < 0$ for all $k \in \mathbb{N}$ provided that $0 < \gamma < \gamma_0$ or $\gamma > \gamma_1$. The details are omitted. Hence, the existence of a $(PS)_{c_{\mathcal{N}^-_{\lambda}}}$ sequence is now established.
\end{proof}

\section{Existence of Solutions in $\mathcal{N}^+_{\lambda}$ and $\mathcal{N}^-_{\lambda}$}\label{secao4}
In this section, we prove the existence of solutions to Problem~\eqref{principal} on $\mathcal{N}_\lambda^+$ and $\mathcal{N}_\lambda^-$. We begin with the case of $\mathcal{N}_\lambda^+$.

\subsection{Existence of a Solution in $\mathcal{N}^+_{\lambda}$} We start by proving that, for each $\lambda \in (0, \lambda^*)$, the functional $J_{\lambda}$ satisfies the $(PS)_{c_{\mathcal{N}^+_{\lambda}}}$ condition.

\begin{proposition}\label{ps}
Suppose that $(A)$, $(B_1)$, and $(V)$ hold. Assume also that $\lambda \in (0,\lambda^*)$ and $\gamma \in (0, \gamma_0) \cup (\gamma_1, \infty)$.
Then $J_{\lambda}: X \to \mathbb{R}$ satisfies the $(PS)_{c_{\mathcal{N}_{\lambda}^+}}$ condition.
\end{proposition}

\begin{proof}
Let $(u_k) \subset \mathcal{N}_{\lambda}^+$ be a $(PS)_{c_{\mathcal{N}_{\lambda}^+}}$ sequence for $J_\lambda$. Recall that Proposition~\ref{Infer} implies that $J_\lambda$ is coercive. Hence $(u_k)$ is bounded in $X$ and there exists $u \in X$ such that $u_k \rightharpoonup u$ in $X$. In view of  the embedding $X \hookrightarrow L^{p^*_s}(\mathbb{R}^N)$, we also that $u_k \rightharpoonup u$ in $L^{p^*_s}(\mathbb{R}^N)$. Consequently,
\[
\int_{\mathbb{R}^N} b(x)|u_k|^{p_s^*-2}u_k\phi\,dx = \int_{\mathbb{R}^N} b(x)|u|^{p_s^*-2}u\phi\,dx + o_k(1), \quad  \phi \in C_0^\infty(\mathbb{R}^N).
\]
Since $X = \overline{C_0^\infty(\mathbb{R}^N)}$, a density argument together with $J'_{\lambda}(u_k)\phi = o_k(1)$ yields $J'_{\lambda}(u)\phi = 0$ for all $\phi \in X$. In particular, $J'_{\lambda}(u)u = 0$.

At this stage, we claim that $u \neq 0$. Indeed, by using the fact that $(u_k)$ is a $(PS)_{c_{\mathcal{N}_{\lambda}^+}}$ sequence, we infer that
\[
c_{\mathcal{N}_{\lambda}^+} + o_k(1) = \lambda \frac{q-p}{pq}\|u_k\|_{q,a}^q + \gamma \frac{p_s^*-p}{p p_s^*}\|u_k\|_{p_s^*,b}^{p_s^*}.
\]
The proof follows by contradiction, assuming $u = 0$. Then Proposition~\ref{aq} says $\|u_k\|_{q,a} = o_k(1)$. As a consequence, we obtain 
\begin{equation}\label{importante}
c_{\mathcal{N}_{\lambda}^+} + o_k(1) = \gamma \frac{p_s^*-p}{p p_s^*}\|u_k\|_{p_s^*,b}^{p_s^*}.
\end{equation}
Taking the limit $k \to \infty$, we obtain $c_{\mathcal{N}^+_{\lambda}} \geq 0$. This is a contradiction with Proposition~\ref{sinaln+} where it was prove that $c_{\mathcal{N}_{\lambda}^+} < 0$. Therefore, $u \neq 0$.
The last assertion implies that $u \in \mathcal{N}_{\lambda} = \mathcal{N}_{\lambda}^+ \cup \mathcal{N}_{\lambda}^-$. Hence, $t^{n,+}(u) = 1$ or $t^{n,-}(u) = 1$. Notice also that
\begin{align*}
J_{\lambda}''(u)(u,u) &= J_{\lambda}''(u)(u,u) - p_s^* J_{\lambda}'(u)u = (p - p_s^*)\|u\|^p + \lambda(-q + p_s^*)\|u\|_{q,a}^q.
\end{align*}
Recall that $u \mapsto \|u\|$ is weakly lower semicontinuous. It follows from the last estimate that
\begin{align*}
J_{\lambda}''(u)(u,u) &\geq \limsup_{k \to \infty} \left[(p - p_s^*)\|u_k\|^p + \lambda(p^*_s - q)\|u_k\|_{q,a}^q\right] \\[1ex]
&= \limsup_{k \to \infty} \left[J_{\lambda}''(u_k)(u_k,u_k) - p_s^* J_{\lambda}'(u_k)u_k\right] = \limsup_{k \to \infty} J_{\lambda}''(u_k)(u_k,u_k).
\end{align*}
By Proposition~\ref{n+ps}, there exists $\mathcal{A} > 0$ such that $J_{\lambda}''(u_k)(u_k,u_k) \geq \mathcal{A}$ for all $k$. Consequently, by using the last estimate, we see that 
\begin{align*}
J_{\lambda}''(u)(u,u) &\geq \liminf_{k \to \infty} J_{\lambda}''(u_k)(u_k,u_k) \geq \mathcal{A} > 0.
\end{align*}
Thus $t^{n,+}(u) = 1$. Recall also that $u_k \rightharpoonup u$ in $X$ with $u \in \mathcal{N}_{\lambda}^+$. Moreover,
\begin{align*}
c_{\mathcal{N}_{\lambda}^+} \leq J_{\lambda}(u) &= J_{\lambda}(u) - \frac{1}{p_s^*} J_{\lambda}'(u)u \\
&= \left(\frac{1}{p} - \frac{1}{p_s^*}\right)\|u\|^p + \lambda\left(-\frac{1}{q} + \frac{1}{p_s^*}\right)\|u\|_{q,a}^q \\[1ex]
&\leq \liminf_{k \to \infty} \left[\left(\frac{1}{p} - \frac{1}{p_s^*}\right)\|u_k\|^p + \lambda\left(-\frac{1}{q} + \frac{1}{p_s^*}\right)\|u_k\|_{q,a}^q\right] \\[1ex]
&= \liminf_{k \to \infty} \left(J_{\lambda}(u_k) - \frac{1}{p_s^*} J_{\lambda}'(u_k)u_k\right) = \liminf_{k \to \infty} J_{\lambda}(u_k) = c_{\mathcal{N}_{\lambda}^+}.
\end{align*}
Hence $c_{\mathcal{N}_{\lambda}^+} = J_{\lambda}(u)$ and $\|u\|^p = \liminf_{k \to \infty} \|u_k\|^p$. Since $X$ is uniformly convex (see \cite{Ambrosio2016}), we conclude that $u_k \to u$ in $X$. This ends the proof.
\end{proof}

\subsection{Proof of Theorem \ref{T1}}
In view of $\gamma \in (0, \gamma_0) \cup (\gamma_1, \infty)$, Proposition~\ref{n+ps} provides a sequence $(u_k) \subset \mathcal{N}^+_{\lambda}$ which is a Palais–Smale sequence at level $c_{\mathcal{N}^+_{\lambda}}$. Notice also that Proposition~\ref{ps} guarantees that, for each $\lambda \in (0,\lambda^*)$, there exists a nonzero function $u \in \mathcal{N}^+_{\lambda}$ such that $u_k \to u$ in $X$. Therefore,
\[
\lim_{k \to \infty} J_{\lambda}(u_k) = J_{\lambda}(u) = c_{\mathcal{N}^+_{\lambda}}.
\]
It follows from Propositions~\ref{sinaln+} and~\ref{crit} that $c_{\mathcal{N}^+_{\lambda}} < 0$ and that $u$ is a weak solution to problem~\eqref{principal}, which completes the proof. \qed

\subsection{Existence of a Solution in $\mathcal{N}^-_{\lambda}$} In our first result, we present a sufficient condition under which the functional $J_\lambda$ satisfies the $(PS)_{c_{\mathcal{N}_\lambda^-}}$ condition.
\begin{proposition}\label{1-}
Suppose that $(A)$, $(B_1)$, and $(V)$ hold. Let $(v_k) \subset \mathcal{N}^-_{\lambda}$ be a $(PS)_{c_{\mathcal{N}^-_{\lambda}}}$ sequence such that
\[
c_{\mathcal{N}^-_{\lambda}} < \frac{s}{N} S_b^{\frac{N}{sp}} \gamma^{-\frac{N-sp}{sp}} + c_{\mathcal{N}^+_{\lambda}}.
\]
 Then $v_k \to v$ in $X$ with $v \neq 0$, and $J_{\lambda}(v) = c_{\mathcal{N}^-_{\lambda}}$.
\end{proposition}

\begin{proof}
Let $(v_k) \subset X$ be a $(PS)_{c_{\mathcal{N}^-_{\lambda}}}$ sequence. Using the fact that $J_\lambda$ is coercive (Proposition~\ref{Infer}), we know that $(v_k)$ is bounded. Hence, up to a subsequence, $v_k \rightharpoonup v$ in $X$ for some $v \in X$.

Firstly, we show that $v \neq 0$. We argue by contradiction, assuming that $v \equiv 0$. Then Proposition~\ref{aq} says that $\|v_k\|_{q,a} = o_k(1)$. Moreover, we observe
\[
0 = J'_{\lambda}(v_k)v_k = \|v_k\|^p - \gamma\|v_k\|_{p_s^*,b}^{p_s^*} + o_k(1).
\]
Define $L_1 := \lim_{k\to\infty} \|v_k\|^p = \lim_{k\to\infty} \gamma\|v_k\|_{p_s^*,b}^{p_s^*}$. In view of Proposition~\ref{combinedresult}, we obtain that $L_1 \geq \zeta > 0$. From the definition of $S_b$,
\[
L_1 = \lim_{k\to\infty} \gamma\|v_k\|_{p_s^*,b}^{p_s^*} \leq \lim_{k\to\infty} \gamma S_b^{-p_s^*/p} \|v_k\|^{p_s^*} = \gamma S_b^{-p_s^*/p} L_1^{p_s^*/p}.
\]
As a consequence, we infer that
\[
L_1 \geq \frac{S_b^{\frac{N}{sp}}}{\gamma^{\frac{N-sp}{sp}}}.
\]
Therefore, we have 
\begin{align*}
c_{\mathcal{N}^-_{\lambda}} &= \lim_{k\to\infty} J_{\lambda}(v_k) = \lim_{k\to\infty} \left[ \left(\frac{1}{p} - \frac{1}{q}\right)\|v_k\|_{q,a}^q + \left(\frac{1}{p} - \frac{1}{p_s^*}\right) \gamma\|v_k\|_{p_s^*,b}^{p_s^*} \right] \\
&= \frac{s}{N} L_1 \geq \frac{s}{N} S_b^{\frac{N}{sp}} \gamma^{-\frac{N-sp}{sp}}.
\end{align*}
This contradicts the hypothesis
\[
c_{\mathcal{N}^-_{\lambda}} < \frac{s}{N} S_b^{\frac{N}{sp}} \gamma^{-\frac{N-sp}{sp}} + c_{\mathcal{N}^+_{\lambda}},
\]
due to the fact that $c_{\mathcal{N}^+_{\lambda}} < 0$, see Proposition~\ref{sinaln+}. Therefore $v \neq 0$.

Since $J'_{\lambda}(v_k) = o_k(1)$ and $v_k \rightharpoonup v$, we obtain $J'_{\lambda}(v)\varphi = 0$ for all $\varphi \in X$. In particular, $J'_{\lambda}(v)v = 0$ and $v \in \mathcal{N}_{\lambda}$. Furthermore, taking into account that $\mathcal{N}_{\lambda}^0 = \emptyset$ (Proposition~\ref{combinedresult}), we deduce that $v \in \mathcal{N}_{\lambda}^+$ or $v \in \mathcal{N}_{\lambda}^-$.

Assume by contradiction that $v \in \mathcal{N}_{\lambda}^+$. Define $w_k := v_k - v$. Then $w_k \rightharpoonup 0$ in $X$. The Br\'ezis--Lieb lemma yields
\begin{equation}\label{b1}
\left\{
\begin{array}{ll}
J'_{\lambda}(w_k)w_k = J'_{\lambda}(v_k)v_k - J'_{\lambda}(v)v + o_k(1),\\[2mm]
J_{\lambda}(w_k) = J_{\lambda}(v_k) - J_{\lambda}(v) + o_k(1).
\end{array}
\right.
\end{equation}
Once again by using that $(v_k)$ is a $(PS)_{c_{\mathcal{N}^-_{\lambda}}}$ sequence we deduce that 
\begin{equation}\label{b2}
J'_{\lambda}(w_k)w_k = o_k(1),\,\,
J_{\lambda}(w_k) = - J_{\lambda}(v) + c_{\mathcal{N}^-_{\lambda}} + o_k(1).
\end{equation}
In view of Proposition~\ref{aq} we obtain that $\|w_k\|_{q,a} = o_k(1)$. Define
\[
L := \lim_{k\to\infty} \|w_k\|^p = \lim_{k\to\infty} \gamma\|w_k\|_{p_s^*,b}^{p_s^*}.
\]
Assume that $L > 0$. Then as before we deduce $L \geq S_b^{\frac{N}{sp}} \gamma^{-\frac{N-sp}{sp}}$. On the other hand, we check that
\[
J_{\lambda}(w_k) = \left(\frac{1}{p} - \frac{1}{p_s^*}\right)\|w_k\|^p + o_k(1).
\]
From \eqref{b1} and \eqref{b2} we infer that
\begin{align*}
c_{\mathcal{N}^-_{\lambda}} &= \lim_{k\to\infty} J_{\lambda}(v_k) = J_{\lambda}(v) + \left(\frac{1}{p} - \frac{1}{p_s^*}\right)L \\
&= J_{\lambda}(v) + \frac{s}{N} L \geq J_{\lambda}(v) + \frac{s}{N} S_b^{\frac{N}{sp}} \gamma^{-\frac{N-sp}{sp}}.
\end{align*}
Since $v \in \mathcal{N}_{\lambda}^+$, we observe that $J_{\lambda}(v) \geq c_{\mathcal{N}^+_{\lambda}}$. Hence
\[
c_{\mathcal{N}^-_{\lambda}} \geq \frac{s}{N} S_b^{\frac{N}{sp}} \gamma^{-\frac{N-sp}{sp}} + c_{\mathcal{N}^+_{\lambda}},
\]
contradicting the hypothesis. Therefore, $L = 0$ and $\|w_k\| \to 0$. Once again, the uniform convexity of $X$ implies that $w_k \to 0$ in $X$, i.e., $v_k \to v$ in $X$. Furthermore, by using the fact that $(v_k) \subset \mathcal{N}^-_{\lambda}$ and $\mathcal{N}^-_{\lambda}$ is closed (Proposition~\ref{combinedresult}), we obtain $v \in \mathcal{N}^-_{\lambda}$ and
\[
\lim_{k\to\infty} J_{\lambda}(v_k) = J_{\lambda}(v) = c_{\mathcal{N}^-_{\lambda}}.
\]
This completes the proof.
\end{proof}

\begin{proposition}\label{niv}
Suppose that $\lambda \in (0,\lambda^*)$ and $\gamma > 0$. Then,
\[
c_{\mathcal{N}_{\lambda}^-} < \frac{s}{N} S_b^{\frac{N}{sp}} \gamma^{1-\frac{N}{sp}}.
\]
\end{proposition}

\begin{proof}
Let $(w_k) \subset X \backslash \{0\}$ be a minimizing sequence for $S_b$. In view of Proposition~\ref{proje}, there exists a sequence $t^{n,-}(w_k)$ such that $t^{n,-}(w_k) w_k \in \mathcal{N}_{\lambda}^-$. Hence,
\begin{align}\label{varphi1}
c_{\mathcal{N}_{\lambda}^-}
&\leq
J_{\lambda}(t^{n,-}(w_k) w_k) \nonumber \\
&=
\frac{(t^{n,-}(w_k))^p}{p}\|w_k\|^p
-
\frac{\lambda(t^{n,-}(w_k))^q}{q}\|w_k\|_{q,a}^q
-
\frac{\gamma(t^{n,-}(w_k))^{p_s^*}}{p_s^*}\|w_k\|_{p_s^*,b}^{p_s^*}.
\end{align}
Consider the auxiliary function $\varphi_{w_k} : (0,\infty) \to \mathbb{R}$ defined by
\[
\varphi_{w_k}(t) = \frac{t^p}{p}\|w_k\|^p - \gamma\frac{t^{p_s^*}}{p_s^*}\|w_k\|_{p_s^*,b}^{p_s^*}.
\]
Since $p_s^* > p$, the unique global maximum of $\varphi_{w_k}$ occurs at
\[
t_0 = \left[ \frac{1}{\gamma} \frac{\|w_k\|^p}{\|w_k\|_{p_s^*,b}^{p_s^*}} \right]^{\frac{1}{p_s^*-p}}.
\]
A straightforward computation shows that
\[
\max_{t>0} \varphi_{w_k}(t)
= \frac{s}{N} \gamma^{-\frac{p}{p_s^*-p}} \left[ \frac{\|w_k\|^p}{\|w_k\|_{p_s^*,b}^{p}} \right]^{\frac{p_s^*}{p_s^*-p}}.
\]
Therefore,
\[
c_{\mathcal{N}_{\lambda}^-}
\leq
\max_{t>0} \varphi_{w_k}(t)
- \frac{\lambda(t^{n,-}(w_k))^q}{q} \|w_k\|_{q,a}^q
= \frac{s}{N} \gamma^{-\frac{p}{p_s^*-p}}
\left[ \frac{\|w_k\|^p}{\|w_k\|_{p_s^*,b}^{p}} \right]^{\frac{p_s^*}{p_s^*-p}}
- \frac{\lambda(t^{n,-}(w_k))^q}{q} \|w_k\|_{q,a}^q.
\]
Since $(w_k)$ is a minimizing sequence for $S_b$, it follows that
\[
c_{\mathcal{N}^-_{\lambda}} \leq \frac{s}{N}\left(S_b + \frac{1}{k}\right)^{\frac{p_s^*}{p_s^*-p}} \gamma^{-\frac{p}{p_s^*-p}}
- \frac{\lambda (t^{n,-}(w_k))^q}{q} \|w_k\|_{q,a}^q.
\]
Using the inequality $(a + b)^{\ell} \leq a^{\ell} + \ell(a+b)^{\ell-1}b$ for $a,b \ge 0$, $\ell \ge 1$, we deduce that
\begin{equation}\label{eq25}
c_{\mathcal{N}^-_{\lambda}} \leq \frac{s}{N} S_b^{\frac{p_s^*}{p_s^*-p}} \gamma^{-\frac{p}{p_s^*-p}}
+ \frac{s}{N} \gamma^{-\frac{p}{p_s^*-p}} \left(S_b + \frac{1}{k}\right)^{\frac{p_s^*}{p_s^*-p} - 1} \frac{p_s^*}{p_s^*-p} \frac{1}{k}
- \frac{\lambda (t^{n,-}(w_k))^q \|w_k\|_{q,a}^q}{q}.
\end{equation}
Moreover, by using that $t^{n,-}(w_k) > t_n(w_k)$, we obtain
\[
c_{\mathcal{N}^-_{\lambda}} < \frac{s}{N} S_b^{\frac{p_s^*}{p_s^*-p}} \gamma^{-\frac{p}{p_s^*-p}} + \frac{C}{k}
- \frac{\lambda (t_n(w_k))^q \|w_k\|_{q,a}^q}{q},
\]
where $C = \frac{s}{N} \gamma^{-\frac{p}{p_s^*-p}} \left(S_b + 1\right)^{\frac{p_s^*}{p_s^*-p} - 1} \frac{p_s^*}{p_s^*-p}$. Recall that
\[
t_n(w_k) = \left[ \frac{(p - q)}{(p_s^* - q)\gamma} \frac{\|w_k\|^p}{\|w_k\|_{p_s^*,b}^{p_s^*}} \right]^{\frac{1}{p_s^*-p}}.
\]
Thus,
\[
c_{\mathcal{N}^-_{\lambda}} \leq \frac{s}{N} S_b^{\frac{p_s^*}{p_s^*-p}} \gamma^{-\frac{p}{p_s^*-p}} + \frac{C}{k}
- \frac{\lambda}{q} \left[ \frac{(p - q)}{(p_s^* - q)\gamma} \frac{\|w_k\|^p}{\|w_k\|_{p_s^*,b}^{p_s^*}} \right]^{\frac{q}{p_s^*-p}} \|w_k\|_{q,a}^q.
\]
Without loss of generality, we may assume $\|w_k\|_{p_s^*,b} = 1$ (otherwise replace $w_k$ by $w_k/\|w_k\|_{p_s^*,b}$). Then $\|w_k\|^p \to S_b$ as $k \to \infty$, and
\begin{equation}\label{eq26}
c_{\mathcal{N}^-_{\lambda}} \leq \frac{s}{N} S_b^{\frac{p_s^*}{p_s^*-p}} \gamma^{-\frac{p}{p_s^*-p}} + \frac{C}{k}
- \frac{\lambda}{q} \left[ \frac{(p - q)}{(p_s^* - q)\gamma} \right]^{\frac{q}{p_s^*-p}} S_b^{\frac{q}{p_s^*-p}} \|w_k\|_{q,a}^q.
\end{equation}

We claim that $\|w_k\|_{q,a}^q \ge \sigma$ for some $\sigma > 0$ and all large $k$. Indeed, choose $r \in (p, p_s^*)$. In virtue of interpolation and the continuous embeddings $X \hookrightarrow L^p(\mathbb{R}^N)$ and $X \hookrightarrow L^{p_s^*}(\mathbb{R}^N)$, we have $\|w_k\|_{r,b}^r \le C < \infty$. Hence, Proposition~\ref{dom} implies that $\lim_{r \to p_s^*} \|w_k\|_{r,b}^r = \|w_k\|_{p_s^*,b}^{p_s^*} = 1$. In particular, for $r$ close enough to $p_s^*$ we obtain $\|w_k\|_{r,b}^r \ge 1/2$. The interpolation inequality
\[
\|w_k\|_{r,b} \le \|w_k\|_{q,b}^{\theta} \|w_k\|_{p_s^*,b}^{1-\theta}, \quad \theta \in (0,1),
\]
together with hypothesis $(B_2)$ (which implies $\|w_k\|_{q,b}^q \le \|b/a\|_{\infty} \|w_k\|_{q,a}^q$), yields a uniform lower bound $\|w_k\|_{q,a}^q \ge \sigma$. In view of \eqref{eq26} and taking $k$ large enough we infer that $\frac{\lambda}{q} \left[ \frac{(p - q)}{(p_s^* - q)\gamma} \right]^{\frac{q}{p_s^*-p}} S_b^{\frac{q}{p_s^*-p}} \sigma > \frac{C}{k}$. The last assertion implies that
\[
c_{\mathcal{N}^-_{\lambda}} < \frac{s}{N} S_b^{\frac{p_s^*}{p_s^*-p}} \gamma^{-\frac{p}{p_s^*-p}},
\]
which is the desired inequality.
\end{proof}

\begin{remark}\label{obs11}
Fix $\lambda \in (0,\lambda^*)$. In view of Proposition~\ref{niv}, we have
\[
c_{\mathcal{N}^-_{\lambda}} < \frac{s}{N} S_b^{\frac{N}{sp}} \gamma^{1-\frac{N}{sp}}.
\]
Hence, there exists $\eta = \eta(\lambda) > 0$ such that
\[
c_{\mathcal{N}^-_{\lambda}} < \frac{s}{N} S_b^{\frac{N}{sp}} \gamma^{1-\frac{N}{sp}} - \eta.
\]
\end{remark}

\begin{proposition}\label{nivelbaixo}
There exists $\delta_0 > 0$ such that for all $\lambda \in (0,\delta_0)$,
\[
c_{\mathcal{N}^-_{\lambda}} < \frac{s}{N} S_b^{\frac{N}{sp}} \gamma^{1-\frac{N}{sp}} + c_{\mathcal{N}^+_{\lambda}}.
\]
\end{proposition}
\begin{proof}
From Remark~\ref{obs11}, for each fixed $\lambda \in (0,\lambda^*)$ there exists $\eta > 0$ with
\[
c_{\mathcal{N}^-_{\lambda}} \le \frac{s}{N} S_b^{\frac{N}{sp}} \gamma^{1-\frac{N}{sp}} - \eta.
\]
In virtue of Proposition~\ref{n++} we know that $\lim_{\lambda \to 0} c_{\mathcal{N}^+_{\lambda}} = 0$ uniformly in $\gamma$. Thus, given $\varepsilon > 0$, we can choose $\delta = \delta(\varepsilon) > 0$ such that $-\varepsilon < c_{\mathcal{N}^+_{\lambda}} < \varepsilon$ for all $\lambda \in (0,\delta)$. Taking $\eta = \varepsilon$ and $\lambda$ sufficiently small, we obtain
\[
c_{\mathcal{N}^-_{\lambda}} < \frac{s}{N} S_b^{\frac{N}{sp}} \gamma^{1-\frac{N}{sp}} + c_{\mathcal{N}^+_{\lambda}},
\]
for every $\lambda \in (0,\delta_0)$ with $\delta_0 := \min\{\delta, \lambda^*\}$. This ends the proof.
\end{proof}

\subsection{Proof of Theorem \ref{T2}}
The proof is split into three cases.

\noindent \textbf{Case 1:} $\lambda \in (0, \min\{\delta_0, \lambda_*\})$ and $\gamma > 0$. 
Let $(v_k) \subset \mathcal{N}^-_{\lambda}$ be a $(PS)_{c_{\mathcal{N}^-_{\lambda}}}$ sequence given by Proposition~\ref{ps-}. Since $J_\lambda$ is coercive, we see that $(v_k)$ is bounded. Hence, there exists $v \in X$ with $v_k \rightharpoonup v$ in $X$. It follows from Propositions~\ref{1-} and \ref{nivelbaixo} that $v_k \to v$ in $X$ (up to a subsequence). Since $\mathcal{N}^-_{\lambda}$ is closed, $v \in \mathcal{N}^-_{\lambda}$ and $J_{\lambda}(v) = c_{\mathcal{N}^-_{\lambda}}$. Recall that $\lambda < \lambda_*$. An argument analogous to the proof of Proposition~\ref{sinal1} shows that $J_{\lambda}(v) > 0$. We omit the details.

\noindent \textbf{Case 2:} Assume that $\delta_0 > \lambda_*$ where $\lambda = \lambda_*$ and $\gamma > 0$. 
As in the previous case, there exists $v \in \mathcal{N}^-_{\lambda}$ with $J_{\lambda}(v) = c_{\mathcal{N}^-_{\lambda}}$. Let $w \in X \backslash \{0\}$ be such that $\Lambda_e(w) = \lambda_*$. Then $t^{n,-}(w) = t_e(w) = 1$. Consequently, 
\[
\lambda = \lambda_* = \Lambda_e(w) = \Lambda_n(w) = R_e(t^{n,-}(w)w).
\]
Thus $J_{\lambda}(w) = 0$. Here was used the fact that $w \in \mathcal{N}^-_{\lambda}$. Hence, $J_{\lambda}(v) \le 0$. On the other hand, $\lambda \le R_e(t_e(v)v)$ and $v \in \mathcal{N}^-_{\lambda}$ together with $t_n(v) < t_e(v) \le t^{n,-}(v) = 1$ imply $\lambda_* = \lambda = \Lambda_n(v) \le \Lambda_e(v)$. Hence $J_{\lambda}(v) \ge 0$, see Remark~\ref{o1}. Therefore, we obtain that $J_{\lambda}(v) = 0$.

\noindent \textbf{Case 3:} $\delta_0 > \lambda_*$, $\lambda \in (\lambda_*, \delta_0)$ and $\gamma \in (0, \gamma_0) \cup (\gamma_1, \infty)$. 
Proceeding as in Case~1, we obtain a function $v \in \mathcal{N}^-_{\lambda}$ with $J_{\lambda}(v) = c_{\mathcal{N}^-_{\lambda}}$. Moreover, by using Proposition~\ref{sinal1} (ii), we infer that $J_{\lambda}(v) < 0$. This completes the proof. \qed

\subsection{Proof of Corollary \ref{coro1}} The proof follows immediately by applying Theorems \ref{T1} and \ref{T2}, together with the fact that $\mathcal{N}^+_{\lambda} \cap \mathcal{N}^-_{\lambda} = \emptyset$.\qed

\appendix
\section{Auxiliary Results} \label{apendiceA}
In this appendix, we collect some auxiliary results that are used throughout the paper. Before stating the first proposition, we provide explicit examples of functions $a$ and $b$ satisfying all our assumptions.

\begin{exm}\label{ex}
Consider the functions $a,b : \mathbb{R}^N \to \mathbb{R}$ defined by
\[
a(x)=\frac{1}{(1+|x|)^{\alpha}}, \quad 
b(x)=\frac{1}{(1+|x|)^{\beta}},
\]
where
\[
\alpha \in \left(\frac{\beta q}{p_s^*}+\frac{N}{\tilde q},\,\beta\right),\quad
\tilde q=\frac{p_s^*}{p_s^*-q},\quad\text{and}\quad
\beta > N.
\]
Then assumptions $(A)$, $(B_1)$, and $(B_2)$ are satisfied.
\end{exm}

\begin{proof}
The verification follows from standard arguments based on the co-area formula. We omit the details.
\end{proof}

Next, we present an important result from measure theory that is used in the compactness analysis.

\begin{proposition}\label{dom}
Assume that $r_k \in (p, p_s^*)$ and $r_k \to p_s^*$ as $k \to \infty$. Then
\[
\lim_{k \to \infty} \|u\|_{r_k, b} = \|u\|_{p_s^*, b}.
\]
\end{proposition}

\begin{proof}
Let $(r_k) \subset (p,p_s^*)$ be a sequence such that $r_k \to (p_s^*)^-$ as $k \to \infty$. Clearly $b(x)|u|^{r_k} \to b(x)|u|^{p_s^*}$ pointwise as $k \to \infty$. Observe that in the set $|u| \leq 1$, we deduce that $|u|^{r_k} \leq |u|^{p}$. Here, we used the fact that $r_k > p$. Furthermore, in the set $|u| > 1$ we obtain that $|u|^{r_k} \leq |u|^{p_s^*}$ due to the fact that $r_k < p_s^*$. Hence, using hypothesis $(B_1)$, we see that 
\[
|b(x)|u|^{r_k}| \leq \|b\|_{\infty} (|u|^{p} + |u|^{p_s^*}) \in L^1(\mathbb{R}^N).
\]
Therefore, by the Dominated Convergence Theorem,
\[
\lim_{k \to \infty} \|u\|_{r_k,b}^{r_k}
= \lim_{k \to \infty} \int_{\mathbb{R}^N} b(x)|u|^{r_k} dx
= \int_{\mathbb{R}^N} \lim_{k \to \infty} b(x)|u|^{r_k} dx
= \int_{\mathbb{R}^N} b(x)|u|^{p_s^*} dx
= \|u\|_{p_s^*,b}^{p_s^*}.
\]
This completes the proof.
\end{proof}

In the next result, we employ two additional assumptions on the functions $V$ and $b$ to show that the constant $S_b$ is never attained by a nontrivial function $v \in X$.

\begin{description}
\item[$(V_2)$] $V(x) + \frac{1}{sp}\langle \nabla V(x), x \rangle \geq \alpha_0 > 0$ for all $x \in \mathbb{R}^N$.
\item[$(B_3)$] $\langle \nabla b(x), x \rangle \leq 0$ for all $x \in \mathbb{R}^N$.
\end{description}

\begin{proposition}\label{sbb}
Under assumptions $(V_2)$ and $(B_3)$, there is no function $u_0 \in W^{s,p}(\mathbb{R}^N) \cap C^{1,\theta}(\mathbb{R}^N)$ that attains
\[
S_b = \inf_{w \in X \backslash \{0\}} \frac{\|w\|^p}{\|w\|_{p_s^*,b}^p}.
\]
\end{proposition}

\begin{proof}
Suppose, for contradiction, that $v \in W^{s,p}(\mathbb{R}^N)$ is a minimizer for $S_b$. Then $v$ satisfies the associated Euler--Lagrange equation. In particular, we deduce that
\begin{equation}\label{e12}
[v]^p + \int_{\mathbb{R}^N} V(x)|v|^p\,dx 
= S_b \int_{\mathbb{R}^N} b(x)|v|^{p_s^*}\,dx.
\end{equation}
Consider the functional $J: W^{s,p}(\mathbb{R}^N) \to \mathbb{R}$ defined by
\[
J(v) = \frac{1}{p}[v]^p + \frac{1}{p}\int_{\mathbb{R}^N} V(x)|v|^p\,dx 
- \frac{S_b}{p_s^*}\int_{\mathbb{R}^N} b(x)|v|^{p_s^*}\,dx.
\]
For $t>0$, define the scaled function $v_t(x) = v(x/t)$. A change of variables shows that the map $t \mapsto J(v_t)$ is differentiable and
\begin{align}\label{e11}
\left.\frac{d}{dt}J_{\lambda}(v_t)\right|_{t=1}
&= \frac{N-sp}{p}[v]^p 
+ \frac{N}{p}\int_{\mathbb{R}^N} V(x)|v|^p\,dx 
- \frac{N S_b}{p_s^*}\int_{\mathbb{R}^N} b(x)|v|^{p_s^*}\,dx \nonumber \\[1ex]
&+ \frac{1}{p}\int_{\mathbb{R}^N} \langle \nabla V(x), x \rangle |v|^p\,dx 
- \frac{S_b}{p_s^*}\int_{\mathbb{R}^N} \langle \nabla b(x), x \rangle |v|^{p_s^*}\,dx.
\end{align}
Since $v$ is a critical point of $J$, we have
\[
\left.\frac{d}{dt}J(v_t)\right|_{t=1} = 0.
\]
Combining \eqref{e11} with \eqref{e12}, we obtain
\[
\int_{\mathbb{R}^N} \left( sV(x) + \frac{1}{p}\langle \nabla V(x), x \rangle \right)|v|^p\,dx - \frac{S_b}{p_s^*}\int_{\mathbb{R}^N} \langle \nabla b(x), x \rangle |v|^{p_s^*} dx = 0.
\]
By assumptions $(V_2)$ and $(B_3)$, the first integral is strictly positive unless $v \equiv 0$, while the second integral is nonnegative. Hence, the last identity holds only for $v \equiv 0$. This is a contradiction due to the fact $v$ is a nontrivial minimizer. This completes the proof.
\end{proof}

\section*{Acknowledgments}
The authors acknowledge the financial support from the following agencies. The second author was partially supported by FAPESP (grant 2025/12051-6, postdoctoral fellowship). The fourth author was also partially supported by CNPq (grant 351560/2025-4).

\section*{Declarations}

\noindent\textbf{Ethical Approval}\\
It is not applicable.

\noindent\textbf{Competing interests}\\
There are no competing interests.

\noindent\textbf{Availability of data and materials}\\
All data and materials used in this study are available upon reasonable request. All data can be accessed from this article.

\end{document}